\documentclass[11pt,reqno,a4paper]{amsart}
\usepackage[T1]{fontenc}
\usepackage[utf8]{inputenc}
\usepackage{lmodern,microtype}
\usepackage{libertine}
\usepackage[margin=.9in]{geometry}
\usepackage{amssymb,mathtools,mathrsfs,enumitem,aliascnt,array}
\usepackage[dvipsnames]{xcolor}
\usepackage[pagebackref=true,hidelinks]{hyperref}
\usepackage[nameinlink]{cleveref}
\hypersetup{
  pdftitle={Coinvariant representations of exceptional reflection groups and canonical complexes},
  pdfauthor={Vladimir Dotsenko and Arkady Vaintrob},
  pdfkeywords={complex reflection groups; coinvariant algebras; Lie algebroids; canonical complexes; multiarrangements; logarithmic vector fields}}
\setlist{leftmargin=1.7em,itemsep=2pt,topsep=4pt}
\allowdisplaybreaks[1]
\numberwithin{equation}{section}
\newtheorem{theorem}{Theorem}[section]
\newaliascnt{proposition}{theorem}
\newtheorem{proposition}[proposition]{Proposition}
\aliascntresetthe{proposition}
\newaliascnt{lemma}{theorem}
\newtheorem{lemma}[lemma]{Lemma}
\aliascntresetthe{lemma}
\newaliascnt{corollary}{theorem}
\newtheorem{corollary}[corollary]{Corollary}
\aliascntresetthe{corollary}
\theoremstyle{definition}
\newaliascnt{definition}{theorem}
\newtheorem{definition}[definition]{Definition}
\aliascntresetthe{definition}
\newaliascnt{example}{theorem}
\newtheorem{example}[example]{Example}
\aliascntresetthe{example}
\newaliascnt{problem}{theorem}

\aliascntresetthe{problem}
\theoremstyle{remark}

\crefname{theorem}{Theorem}{Theorems}
\crefname{proposition}{Proposition}{Propositions}
\crefname{lemma}{Lemma}{Lemmas}
\crefname{corollary}{Corollary}{Corollaries}
\crefname{definition}{Definition}{Definitions}
\crefname{example}{Example}{Examples}
\crefname{problem}{Problem}{Problems}
\crefname{section}{Section}{Sections}
\crefname{subsection}{Section}{Sections}
\crefname{table}{Table}{Tables}
\Crefname{table}{Table}{Tables}
\newcommand{\C}{\mathbb C}

\newcommand{\Z}{\mathbb Z}
\newcommand{\A}{\mathcal A}
\newcommand{\BB}{\mathscr B}
\newcommand{\Der}{\operatorname{Der}}
\newcommand{\wt}{\operatorname{wt}}

\newcommand{\Coinv}{\operatorname{Coinv}}
\newcommand{\dd}{\mathrm d}
\newcommand{\eps}{\varepsilon}
\newcommand{\mm}{\boldsymbol m}
\title[Coinvariants of exceptional reflection groups]
{Coinvariant representations of exceptional reflection groups\\ and canonical complexes}
\author{Vladimir Dotsenko}
\address{Institute of Mathematics, Academy of Mathematics and Systems Science, Chinese Academy of Sciences, Beijing, 100190, China}
\address{Institut de Recherche Math\'ematique Avanc\'ee, UMR 7501, Universit\'e de Strasbourg et CNRS, 7 rue Ren\'e-Descartes, 67000 Strasbourg, France}
\email{vdotsenko@unistra.fr}
\author{Arkady Vaintrob}
\address{Department of Mathematics, University of Oregon, Eugene, OR 97403, USA}
\email{vaintrob@uoregon.edu}
\date{}
\begin{document}

\begin{abstract}
  For the symmetric groups and, more generally, the monomial reflection
  groups, the first author realized the graded coinvariant
  representation, up to the natural grading and character shifts, as
  the only cohomology of a twisted logarithmic de Rham complex of an
  invariant arrangement of hyperplanes with multiplicities. We determine
  which exceptional complex reflection groups admit such a realization,
  and, more generally, a realization by the canonical complex of an
  invariant module of polynomial vector fields that is free,
  homogeneous, and closed under the bracket. Exactly $25$ of the $34$
  exceptional groups admit a realization of this more general kind.
  Degrees and codegrees exclude seven groups, and a tangency
  obstruction coming from bracket closure excludes $G_{29}$ and
  $G_{34}$. Exactly $18$ of these $25$ groups,
  namely sixteen groups of rank two together with $G_{25}$ and $G_{26}$,
  admit a realization by an invariant free multiarrangement. The
  six real exceptional groups and $G_{32}$ admit only the more general
  kind of realization. For the eighteen multiarrangements we give
  explicit invariant bases and show that the coinvariant representation
  is the only cohomology, in rank three by a restriction argument.
  We also describe the comparison with the coinvariant representation
  through polynomial quotients, normal jets, and, in rank three, a
  choice of common polynomial representatives.
\end{abstract}

\maketitle

\section{Introduction}\label{sec:intro}
Coinvariant algebras of reflection groups often arise as cohomology.
The classical example is Borel's theorem \cite{Borel}: for the Weyl
group of a compact connected Lie group, the coinvariant algebra is the
complex cohomology of the flag variety
(with doubled degrees).
A different, purely algebraic realization appeared in the first
author's proof of the rational hit conjecture \cite{Dotsenko}. This
conjecture states that, modulo the joint image of the operators
\(\sum_i z_i^{k+1}\partial_{z_i}\) with \(k\geq1\), the polynomials in
\(n\) variables divisible by \(z_1\cdots z_n\) form a graded copy of the
coinvariant representation of the symmetric group, with degrees shifted
by \(n\). The proof obtains this representation as the only cohomology
of a twisted logarithmic de Rham complex. In this paper we determine which
exceptional complex reflection groups admit an analogous realization
by a canonical complex of polynomial vector fields.

Let \(W\subset\mathrm{GL}(V)\), with \(V=\C^n\), be a finite complex
reflection
group, that is, a finite group generated by nonidentity linear
transformations that fix a hyperplane pointwise. These hyperplanes are
called its \emph{mirrors}.
Let
\(S=\C[V]\). By the Chevalley--Shephard--Todd theorem \cite{Chevalley,ST},
the ring of invariants is freely generated by \(n\) homogeneous polynomials,
\[
  S^W=\C[f_1,\ldots,f_n],\qquad  \deg f_1=d_1\leq\cdots\leq d_n=\deg f_n,
\]
and the \emph{coinvariant algebra}
\[
  \Coinv_W=S/(f_1,\ldots,f_n)
\]
is a graded version of the regular representation of \(W\).

In \cite{Dotsenko}, the first author obtained the coinvariant
representations of the symmetric groups and, more generally, the
monomial groups \(G(m,p,n)\) from twisted logarithmic de Rham complexes
of invariant \emph{multiarrangements}, that is, arrangements of
hyperplanes with positive integer multiplicities.
That paper ends with the question of which exceptional
reflection groups admit such constructions, and announces
the existence of natural
candidates for eighteen of them. In \cite{V}, the second author interpreted these
twisted complexes
using \(Q\)-manifolds, which are supermanifolds with
an odd vector field \(Q\) satisfying \(Q^2=0\). This interpretation
allows the logarithmic vector fields of a multiarrangement to be
replaced by a free module of polynomial vector fields closed under the
bracket. Such a module is a Lie algebroid, and the relevant complex is
its canonical complex. We
give
the explicit description of that complex in \cref{subsec:canonical}; no supergeometry is required for
the arguments below.

Fix linear coordinates \(z_1,\ldots,z_n\) on \(V\). We grade polynomial
vector fields and differential forms by
\emph{weight}: each \(z_i\) and \(\dd z_i\) has weight one, and each
\(\partial_{z_i}\) has weight \(-1\).
The Euler field and the volume form
\begin{equation}\label{eq:eulervolume}
  \eps=\sum_{i=1}^n z_i\partial_{z_i},\qquad
  \nu=\dd z_1\wedge\cdots\wedge\dd z_n
\end{equation}
have weights zero and \(n\), respectively. The form \(\nu\) spans
the one-dimensional representation \(\det(V^*)\), on which
\(w\in W\) acts by \(\det(w)^{-1}\). We write \(q^aM\) for a
graded representation \(M\) with all weights increased by \(a\).
For a free bracket-closed submodule \(E\subset\Der S\), the canonical
complex \(\BB(E)\) has terms
\begin{equation}\label{eq:canonicalterms}
  \BB^{-p}(E)=\Lambda^p_SE\otimes_S\Omega^n(V),\qquad 0\leq p\leq n,
\end{equation}
and its degree-zero cohomology is the space of top forms modulo Lie
derivatives along \(E\).
We make the realization problem precise as follows.

\begin{definition}\label{def:realization}
  A \emph{free realization} of \(W\) is a homogeneous \(W\)-invariant
  \(S\)-submodule \(E\subset\Der S\) that is free of rank \(n\), is closed
  under the bracket, and satisfies
  \begin{equation}\label{eq:realization}
    H^k\BB(E)=0\quad(k<0),\qquad
    H^0\BB(E)\simeq q^n\det(V^*)\otimes\Coinv_W
  \end{equation}
  as graded \(W\)-representations.
\end{definition}

The rational hit theorem is the model for this definition.
As shown in \cite{Dotsenko},
for the symmetric group acting on \(V=\C^n\) by permuting coordinates, the
operators \(\sum_i z_i^{k+1}\partial_{z_i}\) with \(1\leq k\leq n\) form
a basis of a free realization \(E\). Differentiating once with respect to
each variable identifies the polynomials divisible by \(z_1\cdots z_n\)
with the top forms, and turns
the hit quotient
into
\(\det(V^*)\otimes H^0\BB(E)\).
For this formulation in terms of canonical complexes, see
\cite[Sec.~6]{V}.

Here is an even simpler example. Let \(W=\mu_m\) be the group of \(m\)th roots
of unity, with \(m\geq2\), acting on \(V=\C\) by multiplication. Then
\(S=\C[z]\), \(f_1=z^m\), and
\(\Coinv_W=\C[z]/(z^m)\). For \(E=S X\), where
\(X=z^{m+1}\partial_z\), the canonical complex
\(\BB(E)\) is
\(E\otimes_S\Omega^1(V)\to\Omega^1(V)\). Its differential is the
Lie
derivative, which, in one variable, is
\(\mathcal L_{a(z)\partial_z}(b(z)\dd z)=(ab)'\dd z\).
Therefore
\[
\mathcal L_X(z^k\dd z)=(m+k+1)z^{m+k}\dd z, \qquad k\geq0.
  \qquad
\]
This map is injective, and its cokernel has basis
\(\dd z,z\dd z,\ldots,z^{m-1}\dd z\), of weights \(1,\ldots,m\).
Since \(\dd z\) spans \(\det(V^*)\), this cokernel is
\(q\det(V^*)\otimes\Coinv_W\).
Finally, \(X\) is invariant and \(SX\) is bracket-closed, so \(E\) is
a free realization. Notice that \(X=f_1\eps\).

The analogous construction \(E=f_1D(\A_W)\), where \(\A_W\) is the
reflection arrangement and \(D(\A_W)\) is the module of polynomial vector
fields tangent to all mirrors, works for complexified real reflection groups
and for Shephard groups, the symmetry groups of regular complex
polytopes. Moreover, these are exactly the irreducible reflection
groups admitting a realization of the form \(fL\), where \(f\) is a
nonconstant homogeneous invariant and \(L\) is free and bracket-closed
with a homogeneous invariant basis (\cref{prop:hessian}). This covers
\(21\) of the \(34\) exceptional groups. Our main theorem decides the
remaining thirteen and also classifies
those that can be realized
by invariant multiarrangements.

\begin{theorem}\label{thm:main}
  Let \(W\) be one of the \(34\) exceptional irreducible complex
  reflection groups \(G_4,\ldots,G_{37}\). Then \(W\) admits a free
  realization if and only if it is not one of
  \[
    G_{12},\ G_{13},\ G_{22},\ G_{24},\ G_{27},\ G_{29},\ G_{31},\
    G_{33},\ G_{34}.
  \]
  A free realization
  as the logarithmic module of an invariant free multiarrangement exists
  if and only if
  \[
    W\in\{G_4,\ldots,G_{11},G_{14},\ldots,G_{21},G_{25},G_{26}\}.
  \]
In particular,
\(25\) out of \(34\)
groups admit free realizations. For each of
  the \(18\) groups in the second list we construct the multiarrangement
  and an invariant basis of its logarithmic module explicitly.
\end{theorem}

\Cref{tab:summary}
presents
the classification. The distinction between
arbitrary free algebroids and logarithmic modules of multiarrangements
is essential: the six real exceptional groups and \(G_{32}\) admit
the realization \(f_1D(\A_W)\), but no invariant free multiarrangement
realizes their coinvariants (\cref{cor:realnomulti,prop:G32}). The
eighteen affirmative cases are exactly the groups for which
the existence of natural candidates was
announced in \cite{Dotsenko}. Our nonexistence
arguments apply to the twisted logarithmic de Rham complexes of all
invariant free multiarrangements, with the grading and character normalized
as in \eqref{eq:realization}. Thus the eighteen affirmative cases give
the full answer to the first author's question
in \cite{Dotsenko}.
\begin{table}[ht]
  \centering
  \small
  \renewcommand{\arraystretch}{1.22}
  \begin{tabular}{@{}
    >{\raggedright\arraybackslash}p{\dimexpr.27\textwidth-1.5\tabcolsep\relax}
    >{\raggedright\arraybackslash}p{\dimexpr.39\textwidth-1.5\tabcolsep\relax}
    >{\raggedright\arraybackslash}p{\dimexpr.15\textwidth-1.5\tabcolsep\relax}
    >{\raggedright\arraybackslash}p{\dimexpr.19\textwidth-1.5\tabcolsep\relax}@{}}
    \hline
    Class (count) & Exceptional groups & Free realization & Multiarrangement\\
    \hline
    Rank two (\(16\))
                  & \(G_4\)--\(G_{11}\), \(G_{14}\)--\(G_{21}\)
                                       & Yes & Yes\\
    Rank-three Shephard (\(2\))
                  & \(G_{25},G_{26}\)
                                       & Yes & Yes\\
    Real exceptional (\(6\))
                  & \(G_{23},G_{28},G_{30},G_{35},G_{36},G_{37}\)
                                       & Yes & No\\
    Rank-four Shephard (\(1\))
                  & \(G_{32}\)
                                       & Yes & No\\
    Excluded (\(9\))
                  & \(G_{12},G_{13},G_{22},G_{24},G_{27}\),
                    \(G_{29},G_{31},G_{33},G_{34}\)
                                       & No & No\\
    \hline
  \end{tabular}
  \caption{The two realization classifications for the exceptional groups.}
  \label{tab:summary}
\end{table}

The first obstruction to the existence of a free realization is
representation-theoretic. We compare the alternating sum of the graded
characters of the terms of the canonical complex with the graded
character prescribed by \eqref{eq:realization}. This forces every free
realization to have an invariant basis of weights \(d_1,\ldots,d_n\).
On the other hand, the invariant vector fields form a free
\(S^W\)-module with basis weights called the \emph{codegrees}
\(d_1^*,\ldots,d_n^*\). Expressing the generators of a realization in
such a basis gives a matching condition: each degree must be matched
to a codegree, with difference equal to the degree of a nonzero
homogeneous invariant polynomial. This excludes seven groups. For
instance, \(G_{12}\) has degrees \(6,8\) and codegrees \(0,10\). Every
invariant field of weight below \(10\) is a multiple of the Euler field,
so fields of weights \(6\) and \(8\) cannot be independent.

For \(G_{29}\) and \(G_{34}\), the matching condition holds. Here the
basis field of smallest weight must be \(f_1\eps\), and bracket closure
forces every invariant vector field of weight below the largest codegree to be tangent to \(f_1=0\).
In unitary coordinates, the composite
\(\nabla\bar f_1\circ\nabla f_1\colon V\to V\) of the gradient maps of
\(f_1\) and of the polynomial \(\bar f_1\) with complex conjugate
coefficients is the coefficient map of an invariant vector field. Its
weight \(d_1(d_1-2)\) is below the largest codegree, but the field is
not tangent to \(f_1=0\).

How does one construct the logarithmic modules in the affirmative
cases?
Such a module
needs to have
an invariant basis of weights \(d_1,\ldots,d_n\),
so the coefficient determinant of this basis has
degree \(n+\sum_i d_i\). Invariant vector fields are tangent to every
mirror, so the determinant is divisible by the product of the linear
forms defining the mirrors, which has smaller degree. We must therefore
account for the remaining degree, either by raising the multiplicities
of some mirrors or by adding new hyperplanes. For each of the sixteen
groups of rank two, one of the two methods suffices. For
\(G_7,G_{11},G_{15},G_{19}\) we raise the multiplicity of one orbit of
mirrors, and for the twelve rank-two Shephard groups we add the
zero-lines of \(f_1\), each with multiplicity two. In rank three
we use both constructions.
The nine planes that we add for \(G_{25}\)
are also
mirrors of the larger group \(G_{26}\), and for \(G_{26}\) we raise their multiplicity. This allows us to treat the two groups together.

There is
another
question. Once concentration is
established, the character calculation guarantees the existence of an isomorphism in \eqref{eq:realization}, but does not provide a map.
We show that it is possible to see such a map on polynomials.
In each construction, a basis field of the form \(F\eps\) first reduces the
calculation to \(S/(F)\). For the twelve rank-two Shephard groups, the
second basis field then accounts for the rest of the coinvariant ideal, so the
cohomology and coinvariant quotients of \(S\)
coincide. For \(G_7,G_{11},G_{15},G_{19}\),
the two quotients are identified by a graded linear automorphism of \(S/(F)\) that
rescales the coefficients in the expansions normal to the mirrors of one orbit.
For \(G_{25}\) and \(G_{26}\), we choose a common space of polynomial representatives for
the cohomology and coinvariant quotients. We give these comparisons in
\cref{prop:squarefreebasis,prop:planejets,prop:hessejets}.

In \cref{sec:background} we recall the canonical complex and the
results from \cite{V} used in the paper.
In \cref{sec:obstructions}, we
describe the obstructions that exclude
the nine groups in \cref{thm:main}. We construct realizations
for the sixteen rank-two groups in \cref{sec:ranktwo} and for \(G_{25},G_{26}\)
in \cref{sec:hesse}. Finally, in \cref{sec:multiarrangements}, we show
that the six real exceptional groups and \(G_{32}\) cannot be realized
by invariant free multiarrangements, completing the proof of
\cref{thm:main}.

\section{Canonical complexes and invariant vector fields}\label{sec:background}
In this section we recall the canonical complex and the results from
\cite{V} used in our classification. After reviewing invariant vector
fields and logarithmic modules, we explain why the prescribed
cohomology forces an invariant basis of weights \(d_1,\ldots,d_n\).
We then discuss the common-factor construction and the Hessian
condition that characterizes the groups to which it applies.

\subsection{The canonical complex}\label{subsec:canonical}
Let \(E\subset\Der S\) be a free \(S\)-submodule of rank \(n\), closed
under the bracket. It is a Lie algebroid over \(V\): the anchor is the
inclusion, and its bracket satisfies
\([X,aY]=a[X,Y]+X(a)Y\) for \(a\in S\).

The \emph{canonical complex} \(\BB(E)\) of \(E\), in the description of
\cite{V}, has the terms \eqref{eq:canonicalterms}, placed in
nonpositive cohomological degrees. Its differential
\(\partial:\BB^{-p}(E)\to\BB^{-p+1}(E)\) is
\begin{align*}
  \partial(X_1\wedge\cdots\wedge X_p\otimes\sigma)
  ={}&\sum_{i=1}^p(-1)^{i+1}
  X_1\wedge\cdots\widehat X_i\cdots\wedge X_p
  \otimes\mathcal L_{X_i}\sigma\\
  &+\sum_{1\leq i<j\leq p}(-1)^{i+j+1}[X_i,X_j]\wedge
  X_1\wedge\cdots\widehat X_i\cdots\widehat X_j
  \cdots\wedge X_p\otimes\sigma.
\end{align*}
Here \(\mathcal L_X\) is the Lie derivative on forms. In coordinates,
for \(X=\sum_i a_i\partial_{z_i}\) and the volume form \(\nu\) of
\eqref{eq:eulervolume}, it acts on a top form by
\[
  \mathcal L_X(g\nu)
  =\bigl(X(g)+g\operatorname{div}_\nu X\bigr)\nu,
  \qquad
  \operatorname{div}_\nu X=\sum_i\partial_{z_i}a_i.
\]
For computations, we use the operators \(B_X\colon S\to S\),
defined for a vector field \(X\) by
\begin{equation}\label{eq:BX}
  B_X(g)=\operatorname{div}_\nu(gX)=X(g)+g\operatorname{div}_\nu X ,
\end{equation}
so that \(\mathcal L_X(g\nu)=B_X(g)\nu\). For \(a\in S\) we have
\(B_{aX}(g)=B_X(ag)\). Hence, if \(Y_1,\ldots,Y_n\) is an \(S\)-basis of
\(E\), the Lie derivatives along \(Y_1,\ldots,Y_n\) already span the image
of the last differential, and
\begin{equation}\label{eq:H0}
  H^0\BB(E)=\biggl(S\Big/\sum_{i=1}^n B_{Y_i}(S)\biggr)\nu .
\end{equation}

Contraction identifies \(\BB(E)\) with a subcomplex of polynomial
differential forms:
\[
  X_1\wedge\cdots\wedge X_p\otimes\sigma
  \longmapsto\iota_{X_1}\cdots\iota_{X_p}\sigma
  \in\Omega^{n-p}(V).
\]
With this order of contractions, \(\partial\) becomes the de Rham
differential \(\dd\), and \(\Omega^{n-p}(V)\) is placed in degree
\(-p\). This is why we use top forms as coefficients: contraction with
vector fields turns them into forms of lower degree, and for
\(E=\Der S\) the canonical complex is the whole polynomial de Rham
complex. In the language of \cite{V}, \(\BB(E)\) is the complex of
sections of the canonical line bundle of the \(Q\)-manifold \(E[1]\).

The weight grading from \cref{sec:intro} is separate from this
cohomological grading. A vector field whose coefficients have
homogeneous degree \(k\) has weight \(k-1\), while \(g\nu\) has weight
\(\deg g+n\). We add these weights in each exterior product and
tensor product. The differential \(\partial\) preserves the resulting
total weight.

The group acts on functions by \((w\cdot g)(z)=g(w^{-1}z)\) and on
vector fields by
\((w\cdot X)(z)=wX(w^{-1}z)\).
On differential forms it acts by pullback along \(w^{-1}\); in
particular,
\[
  w\cdot\nu=\det(w)^{-1}\nu.
\]
These actions preserve weights. If \(E\) is homogeneous and
\(W\)-invariant, they preserve every term of \(\BB(E)\) and commute
with its differential, so its cohomology consists of graded
\(W\)-representations.

\subsection{Degrees, codegrees, and logarithmic modules}\label{subsec:codegrees}
From now on, we assume that \(W\subset\mathrm{GL}(V)\), with
\(V=\C^n\), is a nontrivial irreducible finite complex reflection
group, unless stated otherwise. Denote its reflection arrangement by
\(\A_W\), and let \(N=|\A_W|\) be the number of its mirrors.
For each mirror \(H\), choose a linear form \(\alpha_H\) with
\(H=\ker\alpha_H\), and
introduce the degree-\(N\) polynomial
\begin{equation}\label{eq:QW}
  Q_W=\prod_{H\in\A_W}\alpha_H,
\end{equation}
which is called the \emph{defining polynomial} of the arrangement \(\A_W\).

Orlik and Solomon \cite{OS} proved that the
\(S^W\)-module \((\Der S)^W\) of invariant vector fields is free of
rank \(n\). The weights \(d_1^*\leq\cdots\leq d_n^*\) of a
homogeneous \(S^W\)-basis \(X_1,\ldots,X_n\) are called the
\emph{codegrees} of \(W\).
As Orlik and Solomon also showed \cite{OS}, the coefficient matrix of the basis fields \(X_j=\sum_i X_j(z_i)\partial_{z_i}\)
has determinant
\[
  \det\bigl(X_j(z_i)\bigr)_{i,j}=cQ_W,
  \qquad c\in\C^\times.
\]
This determinant is nonzero, so the matrix
is invertible over \(\C(z_1,\ldots,z_n)\). Any \(S\)-linear
relation among the \(X_j\) must therefore have all coefficients
zero: these fields are also linearly independent over \(S\).

There are no nonzero invariant constant vector fields, since
\(V^W=0\). An invariant field of weight zero is a linear map
\(V\to V\) commuting with \(W\), so Schur's lemma makes it a scalar
multiple of the Euler field \(\eps\). Thus \(d_1^*=0\), and, for
\(n\geq2\), \(d_2^*>0\). We choose the homogeneous
\(S^W\)-basis of \((\Der S)^W\) so that \(X_1=\eps\).
Degrees and codegrees are tabulated in \cite[App.~D]{LT}.

A \emph{multiarrangement} \((\A,\mm)\) is a finite collection of
linear hyperplanes \(H=\ker\alpha_H\), with positive integer
multiplicities \(m_H\). Its \emph{defining polynomial} is
\[
  P_{\mm}=\prod_{H\in\A}\alpha_H^{m_H},
\]
and its \emph{logarithmic module} is
\[
  D(\A,\mm)=\{X\in\Der S:
  X(\alpha_H)\in\alpha_H^{m_H}S\text{ for every }H\in\A\}.
\]
When \(\mm=\boldsymbol{1}=(1,\ldots,1)\), we write simply
\(D(\A)\). The multiarrangement is \emph{free} if \(D(\A,\mm)\)
is a free \(S\)-module. If a homogeneous \(S\)-basis has weights
\(w_1,\ldots,w_n\), the coefficient degrees
\(w_1+1,\ldots,w_n+1\) are called its \emph{exponents}.

Freeness can be checked by the classical Saito--Ziegler
determinantal criterion.
\begin{proposition}[\cite{Saito,Ziegler}]\label{prop:saito}
Fields \(X_1,\ldots,X_n\in D(\A,\mm)\) form an \(S\)-basis if and only if
\[
  \det\bigl(X_j(z_i)\bigr)_{i,j}=cP_{\mm}
  \quad\text{for}\quad c\in\C^\times.
\]
\end{proposition}

The module \(D(\A,\mm)\) is closed under the bracket of vector
fields. Indeed, if \(X(\alpha)=\alpha^m a\) and
\(Y(\alpha)=\alpha^m b\), then
\([X,Y](\alpha)=\alpha^m(X(b)-Y(a))\).
If \((\A,\mm)\) is \(W\)-invariant, meaning that \(W\) permutes
the hyperplanes and preserves their multiplicities, then
\(D(\A,\mm)\) is also \(W\)-invariant.

Let us explain why invariant vector fields belong to
\(D(\A_W)\). Fix a mirror \(H\), and let \(s\in W\) be a
reflection whose fixed hyperplane is \(H\). For an invariant
vector field \(X\) and a point \(z\in H\), we have
\[
  X(z)=X(sz)=sX(z).
\]
Thus \(X(z)\) lies in the fixed space of \(s\), which is \(H\).
It follows that the polynomial \(X(\alpha_H)\) vanishes on \(H\)
and is divisible by \(\alpha_H\). This holds for every mirror.

The fields \(X_1,\ldots,X_n\) chosen above therefore belong to
\(D(\A_W)\), and their coefficient determinant is \(cQ_W\).
Applying \cref{prop:saito} gives
\[
  (\Der S)^W=\bigoplus_{i=1}^n S^W X_i,
  \qquad
  D(\A_W)=\bigoplus_{i=1}^n S X_i.
\]
In particular, the exponents of \(\A_W\) are
\(d_1^*+1,\ldots,d_n^*+1\).

In rank two, in coordinates \(x,y\), such a basis consists of
\(\eps\) and the \emph{Hamiltonian vector field} \(\eta\) of \(Q_W\) with
respect to the area form \(\nu=\dd x\wedge\dd y\). It is defined by
\(\iota_\eta\nu=\dd Q_W\), that is,
\begin{equation}\label{eq:hamiltonian}
  \eta=(\partial_yQ_W)\partial_x-(\partial_xQ_W)\partial_y.
\end{equation}
As in Hamiltonian mechanics, \(Q_W\) is constant along the flow of
\(\eta\), and the flow preserves the area form:
\begin{equation}\label{eq:etaidentities}
  \eta(Q_W)=0,\qquad \operatorname{div}_\nu\eta=0.
\end{equation}
Since \(Q_W\) has degree \(N\), the fields \(\eps\) and \(\eta\) have
weights \(0\) and \(N-2\), which are therefore the codegrees
(\cref{lem:rank2invariants}).

\subsection{Invariant bases and their weights}
We recall the constraint on a free realization that will be used
throughout the paper.

\begin{proposition}[{\cite[Prop.~8.6]{V}}]
\label{prop:weights}
If \(E\) is a free realization of \(W\), it has a homogeneous
\(W\)-invariant \(S\)-basis \(Y_1,\ldots,Y_n\) with
\(\wt Y_i=d_i\).
\end{proposition}

\begin{proof}
Let \(\mathfrak m=(z_1,\ldots,z_n)\) and put \(U=E/\mathfrak m E\).
Averaging a graded linear section of \(E\to U\) over \(W\) gives
a \(W\)-equivariant choice of homogeneous lifts. These induce a
surjection \(S\otimes_\C U\to E\) by graded Nakayama. Since \(E\)
is free of rank \(n\), we have \(\dim U=n\), so this is a surjection
between free modules of the same rank and hence an isomorphism.

Write \(U_a\) for the part of weight \(a\). For a graded
\(W\)-representation \(M=\bigoplus_k M_k\), its graded character is
\(\chi_M(g,q)=\sum_k q^k\operatorname{tr}(g\mid M_k)\).
Taking the alternating sum of the graded characters of the terms of
\(\BB(E)\) gives
\[
 q^n\det(g\mid V^*)\chi_S(g,q)\prod_a\det(1-q^a g\mid U_a).
\]
Since the cohomology is concentrated in degree zero, this is also the
graded character of \(H^0\BB(E)\).
On the other hand, the basic invariants form a regular sequence, so
the Koszul resolution gives
\(\chi_{\Coinv_W}(g,q)=\chi_S(g,q)\prod_i(1-q^{d_i})\).
Comparing with \eqref{eq:realization} and cancelling common factors gives
\begin{equation}\label{eq:basischaracter}
  \prod_a\det(1-q^a g\mid U_a)=\prod_i(1-q^{d_i}).
\end{equation}
Take \(g=1\). A weight zero would make the product vanish, and
any negative weights would give a nonzero term of negative lowest
degree. Thus all weights are positive.

Let \(a\) be the smallest weight occurring in \(U\). Comparing the
first nonconstant terms of the two products at \(g=1\), we obtain
\[
  a=d_1,\qquad \dim U_a=\#\{i:d_i=a\}.
\]
Now compare the coefficients of \(q^a\) for an arbitrary \(g\in W\).
Only the factor corresponding to \(U_a\) can contribute on the left,
so
\[
  -\operatorname{tr}(g\mid U_a)=-\#\{i:d_i=a\}=-\dim U_a.
\]
Since the eigenvalues of \(g\) are roots of unity, they must all
equal one. Thus \(W\) acts trivially on \(U_a\). Cancelling
\((1-q^a)^{\dim U_a}\) on both sides of \eqref{eq:basischaracter}
and repeating the argument proves that \(W\) acts trivially on \(U\)
and that its weights are the \(d_i\), with multiplicity. Lifting a
homogeneous basis of \(U\) gives the required invariant basis of \(E\).
\end{proof}

We will also use the converse implication once the vanishing of
negative cohomology has been established.
\begin{lemma}\label{lem:euler}
Let \(E\subset\Der S\) be a homogeneous bracket-closed free
submodule of rank \(n\) with an invariant \(S\)-basis of weights
\(d_1,\ldots,d_n\).
If \(H^k\BB(E)=0\) for \(k<0\), then \(E\) is a free realization.
\end{lemma}

\begin{proof}
For \(g\in W\), the alternating graded character of \(\BB(E)\) is
\[
  q^n\det(g\mid V^*)\chi_S(g,q)\prod_i(1-q^{d_i}).
\]
By the character calculation in the preceding proof, this is
the character of \(q^n\det(V^*)\otimes\Coinv_W\).
Concentration in degree zero makes it the character of
\(H^0\BB(E)\). In each weight, finite-dimensional complex
representations of \(W\) with the same character are isomorphic,
which proves \eqref{eq:realization}.
\end{proof}

\subsection{Common factors and the Hessian condition}\label{subsec:hessian}
Multiplying every field in a free bracket-closed module \(L\) by
the same nonzero polynomial \(f\) gives another free bracket-closed
module \(fL\). When \(L\) has a homogeneous basis containing
\(\eps\), the following result from \cite{V} computes the
canonical cohomology of \(fL\).

\begin{proposition}[{\cite[Thm.~8.1]{V}}]\label{prop:scalar}
Let \(L\subset\Der S\) be free and bracket-closed, with homogeneous
\(S\)-basis \(X_1=\eps,X_2,\ldots,X_n\), and let \(f\ne0\) be homogeneous
of positive degree. Then
\[
  H^0\BB(fL)\simeq S/(f,X_2(f),\ldots,X_n(f))\,\nu
\]
as graded vector spaces.
If the \(n\) polynomials \(f,X_2(f),\ldots,X_n(f)\)
form an \(S\)-regular sequence, then \(H^k\BB(fL)=0\) for \(k<0\).
If a finite linear group fixes \(f\) and the fields \(X_i\), the
isomorphism is equivariant, with the usual action on \(S\) and the
character \(\det(V^*)\) on \(\C\nu\).
\end{proposition}

\begin{proof}
We compute \(H^0\) using \eqref{eq:H0} and the \(S\)-basis
\(fX_1,\ldots,fX_n\) of \(fL\). For homogeneous \(g\in S\),
\eqref{eq:BX} gives
\[
  \begin{aligned}
    B_{f\eps}(g)&=(\deg g+\deg f+n)fg,\\
    B_{fX_i}(g)&\equiv X_i(f)g\pmod{fS}.
  \end{aligned}
\]
The scalar in the first identity is nonzero, so
\(B_{f\eps}(S)=fS\). Modulo \(fS\), the remaining images are
\(X_i(f)S\). Their sum together with \(fS\) is therefore
\((f,X_2(f),\ldots,X_n(f))\), which proves the required isomorphism.
A finite linear group fixing \(f\) and the \(X_i\) preserves
this ideal, so the isomorphism is equivariant, and \(\C\nu\) carries
the character \(\det(V^*)\) because \(w\cdot\nu=\det(w)^{-1}\nu\).
The vanishing in negative degrees is
proved by the second author \cite[Thm.~8.1]{V}, using an elementary
modification along \(f=0\) that identifies the negative cohomology
with Koszul homology over \(S/(f)\).
\end{proof}

The \emph{Hessian map} of a polynomial \(f\) is the \(S\)-linear map
\[
  \operatorname{Hess}(f):\Der S\longrightarrow\Omega^1(V),\qquad
  X\longmapsto\sum_j X(\partial_jf)\,\dd z_j.
\]
Orlik and Solomon \cite[Thms.~1.3 and~5.10]{OS} proved that its
restriction for a lowest-degree basic invariant,
\begin{equation}\label{eq:hessiancondition}
  \operatorname{Hess}(f_1):(\Der S)^W\longrightarrow\Omega^1(V)^W,
\end{equation}
is an isomorphism of \(S^W\)-modules precisely for complexified
real reflection groups and Shephard groups. We call this the
\emph{Hessian condition}.

We recall the construction in the sufficiency direction, since the
fields it produces will also be used for the groups of rank two in
\cref{sec:ranktwo}.
\begin{proposition}[{\cite[Thm.~8.5]{V}}]\label{prop:hessian}
An irreducible reflection group \(W\) has a free realization of the
form \(fL\), with \(f\in S^W\) homogeneous of positive degree and
\(L\subset\Der S\) free and bracket-closed with a homogeneous
invariant \(S\)-basis, if and only if it satisfies the Hessian condition.
In that case \(f=cf_1\) for \(c\in\C^\times\) and
\(L=D(\A_W)\). In particular, \(f_1D(\A_W)\) is a free realization.
For necessity, it suffices that \(H^0\BB(fL)\) have the Hilbert
series in \eqref{eq:realization}; concentration need not be assumed.
\end{proposition}

\begin{proof}
Suppose that \eqref{eq:hessiancondition} is an isomorphism.
The differentials \(\dd f_1,\ldots,\dd f_n\) form an
\(S^W\)-basis of \(\Omega^1(V)^W\) \cite[Lem.~2.21]{OS}.
Since \(d_1\geq2\), we can define invariant fields \(X_i\) by
\[
  \operatorname{Hess}(f_1)(X_i)=(d_1-1)\dd f_i.
\]
They form an \(S^W\)-basis of \((\Der S)^W\).
The Hessian map raises weights by \(d_1\), so
\(\wt X_i=d_i-d_1\).
Euler's identity gives
\(\operatorname{Hess}(f_1)(\eps)=(d_1-1)\dd f_1\),
so \(X_1=\eps\).
By \cref{subsec:codegrees}, the same fields form an \(S\)-basis
of \(D(\A_W)\).

To apply \cref{prop:scalar}, we compute their values on \(f_1\).
Differentiating Euler's identity for \(f_1\) gives
\(\sum_j z_j\partial_j\partial_kf_1=(d_1-1)\partial_kf_1\).
Therefore, evaluating the defining equation for \(X_i\) on
\(\eps\) gives
\[
  (d_1-1)X_i(f_1)=(d_1-1)\dd f_i(\eps)
  =(d_1-1)d_i f_i.
\]
Thus
\begin{equation}\label{eq:hessianbasis}
  X_i(f_1)=d_i f_i.
\end{equation}
The basic invariants form a regular sequence in \(S\), so
\cref{prop:scalar} gives
\(H^0\BB(f_1D(\A_W))\simeq\Coinv_W\nu\) and vanishing in
negative degrees. The fields \(X_i\) and the polynomial \(f_1\)
are invariant, so that proposition also gives the required
graded \(W\)-equivariance.

For the converse, including the assertion about the Hilbert series
alone, see \cite[Prop.~8.4 and Thm.~8.5]{V}.
\end{proof}

Among the exceptional groups, \cref{prop:hessian} applies to the six
real groups \(G_{23},\allowbreak G_{28},\allowbreak G_{30},\allowbreak
G_{35},\allowbreak G_{36},\allowbreak G_{37}\), the twelve
rank-two Shephard groups
\[
  G_4,G_5,G_6,G_8,G_9,G_{10},G_{14},G_{16},G_{17},G_{18},G_{20},G_{21},
\]
and \(G_{25},G_{26},G_{32}\) \cite[Table~1]{OS}. These account for
\(21\) of the positive cases in \cref{tab:summary}.

\section{Obstructions}\label{sec:obstructions}
In this section,
we establish obstructions that allow us to
exclude the nine groups of \cref{thm:main}.
Seven of them fail a matching condition between degrees and codegrees, which
uses only the Euler characteristic of the canonical complex. For the
remaining two, \(G_{29}\) and \(G_{34}\), we also use bracket closure.

\subsection{Matching degrees with codegrees}
Our first obstruction compares the invariant basis of
\cref{prop:weights} with a basis of all invariant vector fields. Each
field in the basis furnished by \cref{prop:weights} can therefore be
expressed in the latter basis with invariant polynomial coefficients.
The degree of such a coefficient is the difference between the weights
of the two fields. To record which differences are possible, we put
\[
  \Gamma_W=\left\{\sum_{i=1}^n a_id_i:a_i\in\Z_{\geq0}\right\}.
\]
This is the additive semigroup generated by the degrees of \(W\).
Since \(S^W=\C[f_1,\ldots,f_n]\), the monomials in the \(f_i\) form a
homogeneous basis of \(S^W\). It follows that the component
\((S^W)_a\) is nonzero exactly when \(a\in\Gamma_W\).

\begin{proposition}\label{prop:codegreeobstruction}
Let \(W\) have degrees \(d_1\leq\cdots\leq d_n\) and codegrees
\(d_1^*\leq\cdots\leq d_n^*\). If \(W\) admits a free realization,
then there is a permutation \(\sigma\in\mathfrak S_n\) such that
\begin{equation}\label{eq:invariantdegreematching}
  d_i-d_{\sigma(i)}^*\in\Gamma_W
  \qquad(1\leq i\leq n).
\end{equation}
In particular, no free realization exists if \(d_k<d_k^*\) for some
\(1\leq k\leq n\).
\end{proposition}

\begin{proof}
Let \(E\) be a free realization, and let \(Y_1,\ldots,Y_n\) be the
invariant basis of \cref{prop:weights}, with \(\wt Y_i=d_i\).
Choose a homogeneous \(S^W\)-basis \(X_1,\ldots,X_n\) of
\((\Der S)^W\) with \(\wt X_j=d_j^*\), and write
\[
  Y_i=\sum_{j=1}^n h_{ij}X_j,\qquad
  h_{ij}\in(S^W)_{d_i-d_j^*}.
\]
The \(S\)-linear independence of the \(Y_i\) implies
\(\det(h_{ij})\ne0\). At least one term in the determinant expansion is
therefore nonzero. The corresponding permutation \(\sigma\) has
\(h_{i,\sigma(i)}\ne0\) for every \(i\), which proves
\eqref{eq:invariantdegreematching}.

Now suppose that \(d_k<d_k^*\). For \(i\leq k\) and \(j\geq k\), the
ordering of the degrees and codegrees gives
\[
  d_i\leq d_k<d_k^*\leq d_j^*.
\]
The difference \(d_i-d_j^*\) is negative and cannot belong to
\(\Gamma_W\). Thus a permutation satisfying
\eqref{eq:invariantdegreematching} would have to send all of
\(1,\ldots,k\) into \(1,\ldots,k-1\), which is impossible.
\end{proof}

The above proof also tells us how to look for a realization by the
logarithmic module of an invariant free multiarrangement \((\A,\mm)\).
Taking determinants in \(Y_i=\sum_jh_{ij}X_j\) and applying
\cref{prop:saito} to both bases, we obtain
\begin{equation}\label{eq:extra}
 P_{\mm}=c Q_W D,\qquad D=\det(h_{ij})\in S^W,\qquad
 \deg D=\sum_i(d_i-d_i^*),\qquad c\in\C^\times .
\end{equation}
Thus \(D\) is an invariant product of linear forms, and its degree is the
total multiplicity that has to be added to the reflection arrangement.
For a group satisfying the Hessian condition, the proof of
\cref{prop:hessian} shows that the codegrees are \(d_i-d_1\), so that
\(\deg D=nd_1\).

The matching condition is also sufficient for the existence of
\(S\)-linearly independent homogeneous invariant vector fields of
weights \(d_1,\ldots,d_n\). Indeed, for a permutation \(\sigma\)
satisfying \eqref{eq:invariantdegreematching}, we may choose nonzero
\(h_i\in(S^W)_{d_i-d_{\sigma(i)}^*}\) and put
\(Y_i=h_iX_{\sigma(i)}\). These fields are independent because the
\(X_j\) are independent over \(S\) and every \(h_i\) is nonzero.
They span a free module with an invariant basis of the right weights,
but bracket closure and the concentration of cohomology remain
additional requirements.

\begin{corollary}\label{cor:sixgroups}
  The groups \(G_{12}\), \(G_{13}\), \(G_{22}\), \(G_{24}\), \(G_{27}\),
  and \(G_{31}\) admit no free realization.
\end{corollary}

\begin{proof}
  \Cref{tab:sixgroups} lists the degrees and codegrees of these six
  groups, taken from \cite[App.~D]{LT}. In each case, the inequality
  \(d_k<d_k^*\) of \cref{prop:codegreeobstruction} holds for the index
  \(k\) in the last column.
\end{proof}

\begin{table}[ht]
  \centering
  \small
  \renewcommand{\arraystretch}{1.2}
  \begin{tabular}{@{}lccc@{}}
    \hline
    \(W\) & degrees & codegrees & \(k\)\\
    \hline
    \(G_{12}\) & \(6,8\) & \(0,10\) & \(2\)\\
    \(G_{13}\) & \(8,12\) & \(0,16\) & \(2\)\\
    \(G_{22}\) & \(12,20\) & \(0,28\) & \(2\)\\
    \(G_{24}\) & \(4,6,14\) & \(0,8,10\) & \(2\)\\
    \(G_{27}\) & \(6,12,30\) & \(0,18,24\) & \(2\)\\
    \(G_{31}\) & \(8,12,20,24\) & \(0,12,16,28\) & \(4\)\\
    \hline
  \end{tabular}
  \caption{Degrees and codegrees of the six groups of
    \cref{cor:sixgroups}. The last column gives an index \(k\) with
    \(d_k<d_k^*\).}
  \label{tab:sixgroups}
\end{table}

A finer check using gaps in the invariant degrees rules out one more
group, \(G_{33}\).

\begin{proposition}\label{prop:G33}
  The group \(G_{33}\) on \(V=\C^5\) admits no free realization.
\end{proposition}

\begin{proof}
  From \cite[App.~D]{LT}, the degrees and codegrees of \(G_{33}\) are
  \[
    (d_1,\ldots,d_5)=(4,6,10,12,18),\qquad
    (d_1^*,\ldots,d_5^*)=(0,6,8,12,14).
  \]
  Suppose that a permutation as in
  \cref{prop:codegreeobstruction} exists. The degree \(4\) must be
  matched with the codegree \(0\), since all other codegrees exceed
  \(4\). The degree \(6\) must then be matched with the codegree \(6\),
  because \(0\) has already been used. Of the remaining codegrees
  \(8,12,14\), only \(8\) does not exceed \(10\), so the degree \(10\)
  must be matched with \(8\). This would require
  \(2=10-8\in\Gamma_{G_{33}}\), whereas every positive element of
  \(\Gamma_{G_{33}}\) is at least \(4\).
\end{proof}

Together, \cref{cor:sixgroups,prop:G33} exclude seven exceptional groups.
The remaining six groups that are neither real nor Shephard groups,
namely \(G_7,G_{11},G_{15},G_{19}\) in rank two, \(G_{29}\) in rank four,
and \(G_{34}\) in rank six, satisfy the matching condition
\eqref{eq:invariantdegreematching}, as one checks from the tables in
\cite{LT}. By \cref{prop:hessian}, none of them has a free realization
of the form \(fL\).

\subsection{Tangency along the lowest invariant}
For \(G_{29}\) and \(G_{34}\), the degrees and codegrees nearly
coincide. To eliminate these groups, we will use bracket closure.
We first show that a free realization would force invariant vector
fields \(X\) of sufficiently small weight to be tangent to the
hypersurface \(f_1=0\), in the sense that \(X(f_1)\in f_1S\), and then
produce an invariant vector field that is not.

The key observation is the following. Suppose that \(E\) is
bracket-closed and has an \(S\)-basis containing \(f_1\eps\). If
\(g\eps\in E\) for some \(g\in S\), then we can express \(g\eps\) in this
basis. Since the basis is linearly independent over the field of
fractions of \(S\), the only nonzero coefficient is that of \(f_1\eps\),
namely \(g/f_1\), and it lies in \(S\). Thus \(E\cap S\eps=Sf_1\eps\). Now
let \(Y\in E\) be homogeneous. The bracket
\[
 [f_1\eps,Y]=(\wt Y)f_1Y-Y(f_1)\eps
\]
belongs to \(E\), and so does \((\wt Y)f_1Y\). Hence
\(Y(f_1)\eps\in E\cap S\eps\), that is, \(Y(f_1)\in f_1S\).

\begin{lemma}\label{lem:tangency}
Suppose that \(n\geq3\) and that the degrees and codegrees of \(W\)
satisfy
\begin{equation}\label{eq:tangencyhyp}
 d_1<d_2<\cdots<d_{n-1}<d_n^*,\qquad
 d_i=d_i^*\quad(2\leq i\leq n-1).
\end{equation}
If \(W\) admits a free realization, then \(X(f_1)\in f_1S\) for every
homogeneous \(W\)-invariant vector field \(X\) with
\(\wt X<d_n^*\).
\end{lemma}

\begin{proof}
  Let \(E\) be a free realization with the invariant basis
  \(Y_1,\ldots,Y_n\) of \cref{prop:weights}. As in the proof of
  \cref{prop:codegreeobstruction}, choose a homogeneous basis
  \(X_1,\ldots,X_n\) of \((\Der S)^W\), with \(X_1=\eps\) and
  \(\wt X_j=d_j^*\), and write
  \[
    Y_i=\sum_{j=1}^n h_{ij}X_j,\qquad
    h_{ij}\in(S^W)_{d_i-d_j^*}.
  \]

  We first examine the shape of the coefficient matrix. If
  \(i\leq n-1\) and \(j>i\), then \(d_j^*>d_i\): for \(j\leq n-1\)
  this follows from \(d_j^*=d_j>d_i\), and for \(j=n\) it follows from
  \(d_n^*>d_{n-1}\geq d_i\). For such \(i,j\) the degree \(d_i-d_j^*\) of
  \(h_{ij}\) is negative, so \(h_{ij}=0\). Thus the matrix \((h_{ij})\) is
  lower triangular, and its determinant is the product of the diagonal
  entries. Since this determinant is nonzero, every diagonal entry
  \(h_{ii}\) is nonzero.
  For \(2\leq i\leq n-1\), the equality \(d_i=d_i^*\) shows that
  \(h_{ii}\) is a nonzero constant. Also
  \(h_{11}\in(S^W)_{d_1}=\C f_1\), since \(d_1<d_2\).
  Rescaling \(Y_1\), we obtain \(Y_1=f_1\eps\).

  By the observation before the lemma, every \(Y_i\) is tangent to
  \(f_1=0\). So is \(X_1=\eps\), since \(\eps(f_1)=d_1f_1\). For
  \(2\leq i\leq n-1\), the triangular shape gives
  \(Y_i-h_{i1}\eps=\sum_{j=2}^{i}h_{ij}X_j\). The block
  \((h_{ij})_{2\leq i,j\leq n-1}\) is lower triangular with nonzero
  constant diagonal entries, hence invertible over \(S^W\). Solving for
  \(X_2,\ldots,X_{n-1}\) shows that these fields are tangent to \(f_1=0\)
  as well.

  Finally, let \(X\) be a homogeneous invariant field of weight
  \(w<d_n^*\), and write \(X=\sum_j a_jX_j\) with
  \(a_j\in(S^W)_{w-d_j^*}\). The coefficient \(a_n\) has negative degree
  \(w-d_n^*\), so it vanishes. Hence \(X\) is an \(S^W\)-combination of
  \(X_1,\ldots,X_{n-1}\), which are tangent to \(f_1=0\), and therefore
  \(X(f_1)\in f_1S\).
\end{proof}

To use \cref{lem:tangency}, we need an invariant vector field of small
weight that is not tangent to \(f_1=0\). We construct it from the
gradient of \(f_1\). The gradient of an invariant polynomial transforms
by the dual representation, so in general it does not define an
invariant vector field. In unitary coordinates, the dual
representation is the complex conjugate representation. Composing
with the gradient of the conjugate polynomial then gives a polynomial
map transforming by the original representation.

For a polynomial \(f\), we write
\(\nabla f=(\partial_1f,\ldots,\partial_nf)^T\) for its gradient,
regarded as a column vector, and \(\bar f\) for the polynomial obtained
by conjugating its coefficients. Thus
\(\bar f(z)=\overline{f(\bar z)}\).

\begin{lemma}\label{lem:gradientfield}
  Suppose that \(W\) acts by unitary matrices in the coordinates
  \(z_1,\ldots,z_n\), and let \(f\in S^W\) be homogeneous of degree
  \(d\geq2\). Then the vector field
  \[
    Z_f=\sum_{i=1}^n\bigl((\partial_i\bar f)\circ\nabla f\bigr)\,\partial_{z_i}
  \]
  is \(W\)-invariant, of weight \(d(d-2)\), and satisfies
  \(Z_f(f)=d\,\bar f(\nabla f)\).
\end{lemma}

\begin{proof}
  For \(g\in W\), differentiating the identity \(f(gz)=f(z)\)
  gives \(g^T\nabla f(gz)=\nabla f(z)\). Since \(g\) is unitary,
  \(g^{-T}=\bar g\), and therefore
  \[
    \nabla f(gz)=\bar g\,\nabla f(z).
  \]
  Conjugating the coefficients in \(f(gz)=f(z)\) gives
  \(\bar f(\bar g w)=\bar f(w)\). Differentiating this identity in
  turn gives
  \[
    \nabla\bar f(\bar g w)=(\bar g)^{-T}\nabla\bar f(w)
    =g\,\nabla\bar f(w).
  \]
  The coefficient map \(F=\nabla\bar f\circ\nabla f:V\to V\) of
  \(Z_f\) thus satisfies
  \[
    F(gz)=\nabla\bar f\bigl(\bar g\,\nabla f(z)\bigr)
    =g\,\nabla\bar f\bigl(\nabla f(z)\bigr)=gF(z).
  \]
  This equivariance of the coefficient map is precisely the
  invariance of the vector field.

  Each component of \(\nabla f\) and of \(\nabla\bar f\) is homogeneous
  of degree \(d-1\). The components of their composition therefore
  have degree \((d-1)^2\), and the weight of the vector field is
  \((d-1)^2-1=d(d-2)\). Finally, put \(w=\nabla f(z)\).
  Euler's identity for the homogeneous polynomial \(\bar f\) gives
  \[
    Z_f(f)(z)=\sum_{i=1}^n(\partial_i\bar f)(w)\,w_i
    =d\,\bar f(w)=d\,\bar f(\nabla f(z)).\qedhere
  \]
\end{proof}

\begin{theorem}\label{thm:G29G34}
  The groups \(G_{29}\) and \(G_{34}\) admit no free realization.
\end{theorem}

\begin{proof}
  By \cite[App.~D]{LT},
their
  degrees and codegrees are
  \[
    G_{29}:\ (4,8,12,20),\ (0,8,12,16);\qquad
    G_{34}:\ (6,12,18,24,30,42),\ (0,12,18,24,30,36),
  \]
  so both groups satisfy \eqref{eq:tangencyhyp}. If either group had a
  free realization, then by \cref{lem:tangency} every invariant vector
  field of weight less than \(d_n^*\) would be tangent to \(f_1=0\).
  We work in unitary models with basic invariants \(f_1\) having real
  coefficients, so that \(\bar f_1=f_1\). By
  \cref{lem:gradientfield}, the field \(Z_{f_1}\) has weight
  \(d_1(d_1-2)\), which is \(8<16\) for \(G_{29}\) and \(24<36\) for
  \(G_{34}\). Tangency would imply that \(f_1\) divides
  \(d_1f_1(\nabla f_1)\), and hence that
  \(f_1(\nabla f_1(v))=0\) whenever \(f_1(v)=0\). For each group we
  now give a point \(v\) for which this implication fails.

  \emph{The group \(G_{29}\).} We use the model of
  \cite[proof of Thm.~4.1]{Davis}, whose generators are unitary. In
  this model,
  \[
    f_1=z_1^4+z_2^4+z_3^4+z_4^4-12z_1z_2z_3z_4
  \]
  is a basic invariant of lowest degree. Let \(v=(1,1,t,0)\) with
  \(t^4=-2\). Then \(f_1(v)=0\), while
  \(\nabla f_1(v)=4(1,1,t^3,-3t)\), and
  \[
    f_1(\nabla f_1(v))=4^4f_1(1,1,t^3,-3t)
    =4^4\bigl(2+t^{12}+117t^4\bigr)=-240\cdot4^4\ne0.
  \]

  \emph{The group \(G_{34}\).} In the unitary model of
  \cite[proof of Thm.~5.1, eq.~(5.2)]{Davis}, the sextic
  \[
    f_1=6\sum_{i=1}^6z_i^6
    -5\Bigl(\sum_{i=1}^6z_i^3\Bigr)^2-180\,z_1\cdots z_6
  \]
  is the basic invariant \(m_1\) of Oura and Sekiguchi
  \cite[Sec.~3, Thm.~1]{OuraSekiguchi}, written in the coordinates of
  this model. Since \(d_1=6<d_2=12\), it is a basic invariant of
  lowest degree. Let \(v=(1,t,0,0,0,0)\), where \(r=t^3\) is a root
  of \(r^2-10r+1=0\). In particular, \(r\) and \(t\) are nonzero.
  We have
  \[
    f_1(v)=6(1+r^2)-5(1+r)^2=r^2-10r+1=0.
  \]
  At this point the gradient is
  \[
    \nabla f_1(v)=\bigl(6-30r,\ t^2(6r-30),0,0,0,0\bigr)
    =(6-30r)\bigl(1,-t^{-1},0,0,0,0\bigr).
  \]
  For the second equality, multiply the second coordinate by \(t\)
  and use \(r(6r-30)=-(6-30r)\), which follows from
  \(r^2-10r+1=0\). Since \(f_1(1,s,0,0,0,0)=1-10s^3+s^6\),
  homogeneity now gives
  \[
    f_1(\nabla f_1(v))
    =(6-30r)^6\left(1+\frac{10}{r}+\frac{1}{r^2}\right)
    =\frac{20(6-30r)^6}{r}\ne0.
  \]
  The last equality again uses \(r^2-10r+1=0\), and the expression is
  nonzero because neither \(0\) nor \(1/5\) is a root of this quadratic.
\end{proof}

\section{Rank-two multiarrangements}\label{sec:ranktwo}
In this section we construct free realizations by invariant
multiarrangements for the sixteen exceptional groups of rank two that
are not excluded in \cref{sec:obstructions}, namely
\(G_4,\ldots,G_{11}\) and \(G_{14},\ldots,G_{21}\). For each of them we
also make the isomorphism in \eqref{eq:realization} explicit, as
explained in the introduction.

\medskip
\noindent\emph{Setup.}
Throughout this section, \(W\subset\mathrm{GL}(V)\) is an irreducible
finite complex reflection group of rank two, so \(V=\C^2\). In
coordinates \(x,y\), the Euler field and the volume form
\eqref{eq:eulervolume} are \(\eps=x\partial_x+y\partial_y\) and
\(\nu=\dd x\wedge\dd y\). As in \cref{subsec:codegrees}, \(N\) is the
number of mirrors, \(\alpha_H\) is a linear form with kernel \(H\),
\(Q_W\) is the defining polynomial \eqref{eq:QW} of the reflection
arrangement, of degree \(N\), and \(\eta\) is its Hamiltonian vector
field \eqref{eq:hamiltonian}, of weight \(N-2\). We will often use the
identities \(\eta(Q_W)=0\) and \(\operatorname{div}_\nu\eta=0\) from
\eqref{eq:etaidentities}. For each mirror \(H\) we denote by \(r_H\) the order of the
pointwise stabilizer of \(H\), that is, of the cyclic group of elements
of \(W\) that fix \(H\) pointwise. The group \(W\) permutes its mirrors,
and \(r_H\) is constant on each orbit. For an orbit \(O\) of mirrors, we
write \(p\) for the number of mirrors in \(O\), \(r\) for the common value
of \(r_H\) with \(H\in O\), and
\[
  P=\prod_{H\in O}\alpha_H .
\]
Finally, \(B_X(g)=\operatorname{div}_\nu(gX)\) is the operator
\eqref{eq:BX}. By \eqref{eq:H0}, the degree-zero cohomology of the
canonical complex of a module with basis \(Y_1,Y_2\) is \(S\nu\) modulo
the images of \(B_{Y_1}\) and \(B_{Y_2}\).

\medskip\noindent\emph{Strategy.}
We show in \cref{lem:rank2invariants} below that the codegrees of \(W\)
are \(0\) and \(N-2\), with invariant basis \(\eps,\eta\). By
\cref{prop:weights}, a free realization has an invariant basis
\(Y_1,Y_2\) of weights \(d_1,d_2\).
The sixteen groups split into two cases. The first case consists of
the four groups \(G_7,G_{11},G_{15},G_{19}\), which satisfy
\(d_2=N-2\)
(see \cref{tab:orbits}).
The second case consists of the other twelve groups, the rank-two
Shephard groups listed in \cref{subsec:hessian}. They satisfy the
Hessian condition, so their codegrees are
\(0,d_2-d_1\) by the proof of \cref{prop:hessian}, and therefore
\(d_2=d_1+N-2\). In both
cases
we take \(Y_1=F\eps\), where \(F\) is an invariant
binary form of degree \(d_1\), hence
a product of linear forms. In the first
case, \(Y_2\) has the same weight as \(\eta\),
and we construct it
in \cref{prop:rank2basis} by subtracting from \(\eta\) a suitable multiple of
\(\eps\). In the second
case,
\(Y_2\) has the same weight as \(F\eta\), and we
construct it in \cref{prop:squarefreebasis} by a similar correction of
\(F\eta\). The isomorphism in \eqref{eq:realization} is described in \cref{prop:planejets} for the first case, and in
\cref{prop:squarefreebasis,cor:rank2hessian} for the second.

\begin{lemma}\label{lem:rank2invariants}
  \begin{enumerate}[label=(\alph*)]
  \item For every \(w\in W\), we have \(Q_W\circ w=\det(w)Q_W\). The vector
    field \(\eta\) is \(W\)-invariant and tangent to every mirror, the pair
    \(\eps,\eta\) is an \(S^W\)-basis of \((\Der S)^W\), and the codegrees
    of \(W\) are \(0\) and \(N-2\).
  \item Let \(O\) be an orbit of mirrors, with \(r\) and \(P\) as in the
    setup. Then \(P^r\) is \(W\)-invariant, and \(\eta(P)/P\) is a
    \(W\)-invariant polynomial.
  \end{enumerate}
\end{lemma}

\begin{proof}
  (a) We first show that \(Q_W\) transforms by the determinant. Let \(s\)
  be a reflection with mirror \(H\), so that
  \(\alpha_H\circ s=\det(s)\alpha_H\). The reflection \(s\) permutes the
  other mirrors, so \(Q_W/\alpha_H\) is multiplied by a constant under
  \(s\), and evaluating at a point of \(H\) off the other mirrors shows
  that this constant is one. Hence \(Q_W\circ s=\det(s)Q_W\), and since
  \(W\) is generated by reflections, \(Q_W\circ w=\det(w)Q_W\) for all
  \(w\in W\). Differentiating gives
  \(\nabla Q_W(wz)=\det(w)\,w^{-T}\nabla Q_W(z)\). Now
  \(\eta=J\nabla Q_W\) with \(J=\left(\begin{smallmatrix}0&1\\-1&0
  \end{smallmatrix}\right)\), and \(J\,w^{-T}=\det(w)^{-1}wJ\) for every
invertible \(2\times2\) matrix \(w\), so \(\eta(wz)=w\,\eta(z)\). This is the
invariance of \(\eta\).

To check tangency to a mirror \(H\), write \(Q_W=\alpha_HQ'\), where
\(\alpha_H\) does not divide \(Q'\). Then, by \eqref{eq:etaidentities},
\(0=\eta(Q_W)=\eta(\alpha_H)Q'+\alpha_H\eta(Q')\), so \(\alpha_H\) divides
\(\eta(\alpha_H)\), and \(\eta\) is tangent to \(H\).

Next, \(\det(\eps,\eta)=-x\partial_xQ_W-y\partial_yQ_W
=-\eps(Q_W)=-NQ_W\), so
\(\eps,\eta\) is an \(S\)-basis of \(D(\A_W)\) by \cref{prop:saito}. Every
invariant vector field is tangent to all mirrors, so it can be written
uniquely as \(a\eps+b\eta\) with \(a,b\in S\). Invariance and uniqueness
force \(a,b\in S^W\), so \(\eps,\eta\) is an \(S^W\)-basis of
\((\Der S)^W\), of weights \(0\) and \(N-2\).

(b) If the mirror of a reflection \(s\) lies in \(O\), the argument of
(a) gives \(P\circ s=\det(s)P\), and \(\det(s)^r=1\). If the mirror of
\(s\) is not in \(O\), then \(s\) permutes \(O\), and evaluating at a
point of its mirror off \(O\) gives \(P\circ s=P\). It follows that \(P^r\) is
invariant, and \(P\circ w=\chi(w)P\) for a linear character \(\chi\)
of \(W\). Since \(\eta\) is invariant, \(\eta(P\circ w)=\eta(P)\circ w\),
so \(\eta(P)\) transforms by the same character and \(\eta(P)/P\) is
invariant. It is a polynomial, because
\(\eta(P)/P=\sum_{H\in O}\eta(\alpha_H)/\alpha_H\) and \(\eta\) is
tangent to every mirror.
\end{proof}

\subsection{Increasing the multiplicity on one orbit}
In this subsection we treat \(G_7,G_{11},G_{15},G_{19}\), the groups with
\(d_2=N-2=\wt\eta\). By \eqref{eq:extra}, the defining polynomial of a
realizing multiarrangement has the form \(cQ_WD\), where \(D\) is an
invariant of degree \(d_1\). An orbit \(O\) of mirrors with \(pr=d_1\)
supplies such an invariant, namely \(P^r\). We
therefore raise the multiplicity of each mirror in \(O\) from \(1\) to
\(r+1\). The field \(Y_1=P^r\eps\) belongs to the new logarithmic module
and accounts for the whole factor \(P^r\) of the determinant. The second
field must have the weight \(N-2\) of \(\eta\), so up to a constant factor
it has the form \(\eta-\lambda\eps\), where \(\lambda\) is an invariant of
degree \(N-2\). For each \(H\in O\), we choose \(\lambda\) so as to cancel
the term of degree one in \(\alpha_H\) of the polynomial
\((\eta-\lambda\eps)(\alpha_H)\). Invariance under the pointwise
stabilizer of \(H\) then gives divisibility by \(\alpha_H^{r+1}\). The
construction works for any proper orbit of mirrors, and we state it in this
generality.

\begin{proposition}\label{prop:rank2basis}
  Let \(O\) be an orbit of \(p<N\) mirrors, with \(r\) and \(P\) as in
  the setup. Let
  \((\A_W,\mm)\) be the multiarrangement with \(m_H=r+1\) for \(H\in O\)
  and \(m_H=1\) otherwise, with defining polynomial \(Q_WP^r\). Then
  the vector fields
  \begin{equation}\label{eq:Y1Y2}
    Y_1=P^r\eps,\qquad
    Y_2=\eta-\frac{N-1}{N-p}\,\frac{\eta(P)}{P}\,\eps
  \end{equation}
  form a \(W\)-invariant \(S\)-basis of \(D(\A_W,\mm)\), of weights
  \(pr\) and \(N-2\), and \(\det(Y_1,Y_2)=-NQ_WP^r\).
\end{proposition}

\begin{proof}
  By \cref{lem:rank2invariants}, both fields are invariant, with the
  stated weights. Since \(Y_1\) is a multiple of \(\eps\), we have
  \(\det(Y_1,Y_2)=P^r\det(\eps,\eta)=-NQ_WP^r\). By \cref{prop:saito},
  it remains to check that \(Y_1,Y_2\in D(\A_W,\mm)\). For \(Y_1\), this
  is clear, since \(Y_1(\alpha_H)=P^r\alpha_H\). For \(Y_2\) and
  \(H\notin O\), it follows from the tangency of \(\eta\) to \(H\).

  Let \(H\in O\), and let \(s\) be a generator of the group of elements
  fixing \(H\) pointwise, with \(\det(s)=\zeta\) a primitive \(r\)th root
  of unity. Choose linear coordinates \(u=\alpha_H\) and \(v\) with
  \(u\circ s=\zeta u\) and \(v\circ s=v\). We must show that
  \(u^{r+1}\) divides \(Y_2(u)\), and we do so in two steps: the
  coefficient of \(u\) in \(Y_2(u)\) vanishes, and invariance under \(s\)
  removes all powers \(u^k\) with \(1<k\leq r\).

  Since \(\eta\) is tangent to \(H\), we can write
  \(\eta(u)\equiv c\,uv^{N-2}\pmod{u^2}\) with \(c\in\C\).
  Homogeneity also gives \(\eta(v)|_{u=0}=b\,v^{N-1}\) for a constant
  \(b\). Since \(\eta\) is divergence-free by \eqref{eq:etaidentities},
  \(c+(N-1)b=0\), so its restriction to \(H\) acts as
  \(-c\,v^{N-1}\partial_v/(N-1)\).

  We can now compute the coefficient needed to cancel the linear
  term in \(Y_2(u)\). The other mirrors of \(O\) are not \(u=0\), so
  \((P/u)|_{u=0}\) is a nonzero
  multiple of \(v^{p-1}\). Writing
  \(\eta(P)/P=\eta(u)/u+\eta(P/u)/(P/u)\) and restricting to \(u=0\), we
  obtain
  \[
    \left.\frac{\eta(P)}{P}\right|_{u=0}
    =c\,v^{N-2}-\frac{c\,(p-1)}{N-1}\,v^{N-2}
    =c\,\frac{N-p}{N-1}\,v^{N-2}.
  \]
  Hence \(Y_2(u)=\eta(u)-\frac{N-1}{N-p}\frac{\eta(P)}{P}\,u\equiv0
  \pmod{u^2}\). Finally, invariance of \(Y_2\) gives
  \(Y_2(u)\circ s=Y_2(u\circ s)=\zeta\,Y_2(u)\), so only the powers
  \(u^{1+jr}\) (\(j\geq0\)) occur in \(Y_2(u)\). The power \(u^1\) does
  not occur, so \(u^{r+1}\) divides \(Y_2(u)\).
\end{proof}

The multiplicities in \cref{prop:rank2basis} have the form
\(1+r_Hk_H\), with \(k_H=1\) on \(O\) and zero elsewhere.
Freeness and the existence of invariant bases for such
multiarrangements, supported on the mirrors, follow more generally
from work of Abe, Enomoto, Feigin and Yoshinaga
\cite[Thms.~3.4 and~3.11]{AEFY}. The formula
\eqref{eq:Y1Y2} gives an elementary basis with explicit weights in the
case used here.

The next lemma shows that, for every central multiarrangement of at
least two distinct lines in \(\C^2\), the cohomology of the canonical
complex is concentrated in degree zero. We state a slightly more
general version for use in \cref{sec:hesse}, where restriction to a
plane introduces an extra polynomial factor.

\begin{lemma}\label{lem:rank2concentration}
  Let \((\A,\mm)\) be a central multiarrangement of at least two
  distinct lines in \(\C^2\), and put \(E=D(\A,\mm)\). Then
  \[
    H^k\BB(E)=0\qquad(k<0).
  \]
  More generally, identify \(\BB(E)\) with a subcomplex of polynomial
  differential forms, as in \cref{subsec:canonical}. Then the same
  assertion holds for the complex \(T\BB(E)\), obtained by multiplying
  all these forms by \(T\), with the de Rham differential, where
  \[
    T=\prod_{L\in\A}\alpha_L^{t_L},\qquad t_L\in\Z_{\geq0}.
  \]
\end{lemma}

\begin{proof}
  Let \(P_{\mm}=\prod_{L\in\A}\alpha_L^{m_L}\) be the defining polynomial.
  Every multiarrangement in \(\C^2\) is free \cite{Ziegler}. If
  \(Y_1,Y_2\) is a basis of \(E\), then \(\iota_{Y_1}\iota_{Y_2}\nu\) is a
  nonzero constant multiple of \(P_{\mm}\) by \cref{prop:saito}. Hence,
  under contraction, the complex \(T\BB(E)\) becomes
  \[
    TP_{\mm}S \xrightarrow{\dd} T\{\iota_Y\nu:Y\in E\}
        \xrightarrow{\dd} T\Omega^2(V),
  \]
  in cohomological degrees \(-2,-1,0\).

  Let us check that \(\dd\) maps each term into the next. For a
  polynomial \(G\) we have \(\dd G=\iota_{X_G}\nu\), where
  \(X_G=(\partial_yG)\partial_x-(\partial_xG)\partial_y\) is the Hamiltonian
  field of \(G\), as in \eqref{eq:hamiltonian}. Let \(G=TP_{\mm}g\) with
  \(g\in S\). Both partial derivatives of \(G\) are divisible by \(T\),
  since every linear factor of \(T\) also divides \(P_{\mm}\). For a line
  \(L\in\A\), choose coordinates \(u=\alpha_L\) and \(v\). Then \(X_G(u)\) is
  a constant multiple of \(\partial_vG\), which is divisible by
  \(u^{m_L+t_L}\). Hence the field \(X_G/T\) belongs to \(E\), and
  \(\dd G=T\iota_{X_G/T}\nu\) lies in the middle term. For the second arrow,
  \(\dd(T\iota_Y\nu)=\operatorname{div}_\nu(TY)\nu
  =\bigl(Y(T)+T\operatorname{div}_\nu Y\bigr)\nu\), and \(Y(T)\in TS\)
  because \(Y\) is tangent to every line of \(\A\).

  It remains to prove exactness in degrees \(-2\) and \(-1\). The first
  term contains no nonzero constant, so the first map is injective. Let
  \(\beta=T\iota_Y\nu\) be a closed form, homogeneous of weight \(k\geq1\).
  Then \(\beta=\dd b\) with \(b=k^{-1}\iota_\eps\beta\), a homogeneous
  polynomial of degree \(k\). Since \(Y\) is tangent to every line, the
  pullback of \(\beta\) to each line is zero. Thus \(b\) is constant on
  each line, and \(b(0)=0\) shows that it vanishes there.

  Fix \(L\in\A\), choose a second line \(K\ne L\), and take coordinates
  \(u=\alpha_L\), \(v=\alpha_K\). We have \(b(u,0)=0\), while
  \(\partial_vb\) is a nonzero constant multiple of \(TY(u)\), which is
  divisible by \(u^{m_L+t_L}\). Integrating coefficientwise with respect
  to \(v\), with zero value at \(v=0\), shows that
  \(u^{m_L+t_L}\) divides \(b\). This holds for every \(L\in\A\), so
  \(TP_{\mm}\) divides \(b\), proving exactness. The first assertion is
  the case \(T=1\).
\end{proof}

\begin{theorem}\label{thm:rank2}
  Let \(W\) be one of the groups \(G_7\), \(G_{11}\), \(G_{15}\), and
  \(G_{19}\), and let \(O\) be an orbit of mirrors with \(pr=d_1\), as
  listed in \cref{tab:orbits}. Then the module
  \(D(\A_W,\mm)\) of \cref{prop:rank2basis} is a free realization of
  \(W\).
\end{theorem}

\begin{proof}
  For these four groups, \(N-2=d_2\) (see \cref{tab:orbits}), so
  \cref{prop:rank2basis} gives an invariant basis of weights \(d_1\) and
  \(d_2\). By \cref{lem:rank2concentration}, the cohomology of
  \(\BB(D(\A_W,\mm))\) is concentrated in degree zero, and
  \cref{lem:euler} completes the proof.
\end{proof}

\begin{table}[ht]
  \centering
  \small
  \renewcommand{\arraystretch}{1.2}
  \begin{tabular}{@{}lccccc@{}}
    \hline
    \(W\) & \(|W|\) & \((d_1,d_2)\) & \(N\) & mirror orbits \((p,r)\) & orbits with \(pr=d_1\)\\
    \hline
    \(G_7\) & \(144\) & \((12,12)\) & \(14\) & \((4,3),\ (4,3),\ (6,2)\) & all three\\
    \(G_{11}\) & \(576\) & \((24,24)\) & \(26\) & \((6,4),\ (8,3),\ (12,2)\) & all three\\
    \(G_{15}\) & \(288\) & \((12,24)\) & \(26\) & \((6,2),\ (8,3),\ (12,2)\) & \((6,2)\)\\
    \(G_{19}\) & \(3600\) & \((60,60)\) & \(62\) & \((12,5),\ (20,3),\ (30,2)\) & all three\\
    \hline
  \end{tabular}
  \caption{The four rank-two groups of \cref{thm:rank2}: for each orbit of
    \(p\) mirrors, \(r\) is the order of the pointwise stabilizer of a
    mirror. In all four cases \(N-2=d_2\), so \(d_2=d_2^*\).}
  \label{tab:orbits}
\end{table}

\begin{example}
  Let us look at \(G_7\), of order \(144\), with degrees \(12,12\) and
  fourteen mirrors: six of order two, forming one orbit, and two orbits
  of four mirrors of order three. Raising the multiplicity of one
  four-mirror orbit to four, or of the six-mirror orbit to three, gives
  an invariant free multiarrangement of total multiplicity
  \(26=13+13\). For a four-mirror orbit with product \(P\),
  \cref{prop:rank2basis} gives the basis
  \[
    Y_1=P^3\eps,\qquad
    Y_2=\eta-\frac{13}{10}\,\frac{\eta(P)}{P}\,\eps,
  \]
  both of weight \(12\). By \cref{thm:rank2}, the degree-zero cohomology
  of the canonical complex has Hilbert series
  \(q^2(1+q+\cdots+q^{11})^2\), and its dimension is \(144=|G_7|\).
\end{example}

\subsection{The isomorphism on normal jets}\label{subsec:planejets}
We keep the notation of \cref{prop:rank2basis,thm:rank2}. Thus \(W\) is
one of \(G_7,G_{11},G_{15},G_{19}\), \(O\) is an orbit of mirrors with
\(pr=d_1\), and \(N-2=d_2\). We put
\[
  h=\frac{\operatorname{div}_\nu Y_2}{N-1}
    =-\frac{N}{N-p}\,\frac{\eta(P)}{P}.
\]
The second equality uses \(\operatorname{div}_\nu\eta=0\) from
\eqref{eq:etaidentities} and the fact
that \(\eta(P)/P\) has degree \(N-2\). By
\cref{lem:rank2invariants}, \(h\) is an invariant polynomial of degree
\(d_2\).

By \eqref{eq:H0}, the degree-zero cohomology of the canonical complex of
\(D(\A_W,\mm)\) is \(S\nu\) modulo the images of \(B_{Y_1}\) and
\(B_{Y_2}\). The first image is an ideal: for \(g\in S_k\),
\eqref{eq:BX} gives
\[
  B_{P^r\eps}(g)=\eps(P^rg)+2P^rg=(k+d_1+2)P^rg,
\]
so \(B_{Y_1}(S)=P^rS\). We may therefore work in the quotient ring
\(\bar S=S/(P^r)\). The field \(Y_2\) is tangent to the mirrors of \(O\),
so it maps \(P^rS\) into itself, and hence so does \(B_{Y_2}\). Thus
\(B_{Y_2}\) induces an operator on \(\bar S\), and
\[
  H^0\BB(D(\A_W,\mm))=\bigl(\bar S/B_{Y_2}(\bar S)\bigr)\nu .
\]
Fix a mirror \(H\in O\). Choose a generator \(s\) of its pointwise
stabilizer, which has order \(r\), and linear coordinates
\(u=\alpha_H\), \(v\) with
\[
  u\circ s=\zeta u,\qquad v\circ s=v,
\]
where \(\zeta\) is a primitive \(r\)th root of unity. The \emph{normal
jet} along \(H\) of an element of \(\bar S_k\) is its image in
\(S/(u^r)\), that is, its expansion
\(\sum_{j=0}^{\min(r-1,k)}a_ju^jv^{k-j}\). We compare \(B_{Y_2}\)
with multiplication by \(h\) on these jets.

\begin{proposition}\label{prop:planejets}
There is a graded \(W\)-equivariant linear automorphism \(\varphi\) of
\(\bar S\), rescaling the terms of the normal jets along the mirrors of
\(O\), such that \(\varphi(B_{Y_2}(g))=hg\) in \(\bar S\) for every
\(g\in S\). In particular, \(\varphi\) carries \(B_{Y_2}(\bar S)\) onto
\(h\bar S\), and it induces a graded \(W\)-isomorphism
\[
 H^0\BB(D(\A_W,\mm))\simeq S/(P^r,h)\,\nu=\Coinv_W\,\nu.
\]
\end{proposition}

\begin{proof}
  By \cref{prop:rank2basis}, \(Y_2(u)\in u^{r+1}S\). Both \(h\) and
  \(Y_2(v)\) are fixed by \(s\): for the latter, invariance of \(Y_2\)
  gives \(Y_2(v)\circ s=Y_2(v\circ s)=Y_2(v)\).
  Their expansions therefore involve only powers \(u^{ar}\), so modulo
  \(u^r\) they depend only on \(v\). The definition of \(h\) gives
  \[
    (N-1)h=\partial_uY_2(u)+\partial_vY_2(v)
       \equiv\partial_vY_2(v)\pmod{u^r}.
  \]
  Since \(Y_2(v)\) has degree \(N-1\), its reduction modulo \(u^r\) is a
  multiple of \(v^{N-1}\). It follows that
  \[
    Y_2(v)\equiv hv\pmod{u^r}.
  \]

  These identities also show that \(P\) and \(h\) are coprime. In
  \((u,v)\)-coordinates, the coefficient determinant
  \(uY_2(v)-vY_2(u)\) is a nonzero constant multiple of \(Q_W\), by
  \cref{prop:rank2basis}. Dividing by \(u\) and setting \(u=0\), we see
  that \(Y_2(v)|_{u=0}\ne0\), since \(u\) is a simple factor of \(Q_W\).
  The congruence just proved gives \(h|_{u=0}\ne0\). This holds for every
  \(H\in O\), so \(P\) and \(h\) are coprime. Hence the invariants
  \(P^r,h\) form a homogeneous system of parameters of degrees
  \(d_1,d_2\). The polynomial algebra \(\C[P^r,h]\subseteq S^W\)
  has the same Hilbert series as \(S^W\), so
  \(S^W=\C[P^r,h]\) and \(S/(P^r,h)=\Coinv_W\).

  We now compute the operator on normal jets. The local identities
  above give
  \[
    B_{Y_2}(g)\equiv h\bigl(v\partial_vg+(N-1)g\bigr)\pmod{u^r}.
  \]
  For \(g\in S_k\), let \([g]_j\) denote its term of degree \(j\) in
  \(u\), with \([g]_j=0\) for \(j>k\). Since \(h\) involves only
  powers of \(u^r\), we have \([hg]_j=[h]_0[g]_j\) for \(j<r\).
  The operator \(v\partial_v\) multiplies \([g]_j\) by \(k-j\), so
  \[
    [B_{Y_2}(g)]_j=(k-j+N-1)[hg]_j\qquad(0\leq j<r).
  \]

  To define \(\varphi\), let \(d\geq d_2\). The restriction map
  \[
     \bar S_d\longrightarrow
       \bigoplus_{H\in O}\bigl(S/(\alpha_H^r)\bigr)_d
  \]
  is injective, since the forms \(\alpha_H^r\) are pairwise coprime.
  Both sides have dimension \(pr\), because \(d\geq d_2\geq d_1=pr\),
  so it is an isomorphism. On each summand, let \(\varphi\) divide the
  term of degree \(j\) in \(u\) by \(d+1-j\), which is positive for
  \(0\leq j<r\). In degrees \(d<d_2\), let \(\varphi\) be the identity.
  Since \(d_2=N-2\), the factor \(k-j+N-1\) in the preceding formula
  is \(d+1-j\) when \(d=k+d_2\). Thus
  \(\varphi(B_{Y_2}(g))=hg\) in \(\bar S\).

  Finally, \(\varphi\) commutes with \(W\). The coordinates \(u,v\)
  span the two eigenlines in \(V^*\) of the pointwise stabilizer of
  \(H\), so the decomposition into terms \([\,\cdot\,]_j\) is
  independent of their scaling. The group \(W\) carries these
  decompositions to one another as it permutes the mirrors of \(O\),
  and the rescaling factors depend only on \(d,j\). Hence \(\varphi\)
  induces the stated graded \(W\)-isomorphism.
\end{proof}

\subsection{Adding the zero-lines of a squarefree invariant}
For the twelve rank-two Shephard groups we have \(d_2=d_1+N-2\). The
fields \(f_1\eps\) and \(f_1\eta\) therefore have the weights \(d_1,d_2\),
and they form a basis of the common-factor realization \(f_1D(\A_W)\) of
\cref{prop:hessian}. Their determinant is \(-NQ_Wf_1^2\), so
\eqref{eq:extra} holds with \(D=f_1^2\). To obtain a logarithmic module
with this determinant, we give each zero-line of \(f_1\) multiplicity
two, and we modify \(f_1\eta\) so that it becomes tangent to these lines
to second order. The field \(f_1\eps\) already has this property. The
modification uses the following identity. If \(f=\alpha g\) with
\(\alpha\) linear, then for every vector field \(X\) we have
\begin{equation}\label{eq:double-correction}
   (fX-X(f)\eps)(\alpha)=-\alpha^2 X(g).
\end{equation}
Subtracting \(X(f)\eps\) does not change the determinant of the pair
\(f\eps,fX\), so \(\det(f\eps,fX-X(f)\eps)=f^2\det(\eps,X)\). We will use
the same identity in rank three.

\begin{proposition}\label{prop:squarefreebasis}
  Let \(W\) be an irreducible rank-two reflection group, with \(Q_W\),
  \(N\) and \(\eta\) as in the setup of this section. Let \(f\in S^W\) be a
  nonconstant squarefree homogeneous polynomial of degree \(d\).
  Then \(f\) has no mirror factor. Give each mirror multiplicity one
  and each zero-line of \(f\) multiplicity two, obtaining a
  multiarrangement \((\A,\mm)\) with defining polynomial \(Q_Wf^2\). Its logarithmic
  module has the invariant basis
  \begin{equation}\label{eq:squarefreebasis}
    Y_1=f\eps,\qquad Y_2=f\eta-\eta(f)\eps,
  \end{equation}
  of weights \(d\) and \(d+N-2\). Moreover,
  \begin{equation}\label{eq:squarefreecohom}
    H^{<0}\BB(D(\A,\mm))=0,\qquad
    H^0\BB(D(\A,\mm))\simeq S/(f,\eta(f))\,\nu
  \end{equation}
  as graded \(W\)-representations.
\end{proposition}

\begin{proof}
  If a mirror \(H\) were a factor of \(f\), invariance under its
  pointwise stabilizer, of order \(r_H\geq2\), would force its
  multiplicity in \(f\) to be divisible by \(r_H\). This contradicts
  squarefreeness. The fields in \eqref{eq:squarefreebasis} are
  invariant and tangent to every mirror. Along a factor \(\alpha\)
  of \(f\), double tangency follows from \(Y_1(\alpha)=f\alpha\)
  and \eqref{eq:double-correction}. Their determinant
  is
  \[
    \det(Y_1,Y_2)=f^2\det(\eps,\eta)=-NQ_Wf^2,
  \]
  so \cref{prop:saito} proves the basis assertion. Negative cohomology
  vanishes by \cref{lem:rank2concentration}.

  It remains to compute the degree-zero cohomology. Put \(h=\eta(f)\),
  of degree \(d+N-2\). Since \(\operatorname{div}_\nu\eta=0\) by
  \eqref{eq:etaidentities}, we have
  \(\operatorname{div}_\nu Y_2=h-(d+N)h=-(d+N-1)h\), so \eqref{eq:BX}
  gives, for \(g\in S_k\),
  \begin{align*}
    B_{Y_1}(g)&=(k+d+2)fg,\\
    B_{Y_2}(g)&=f\eta(g)-(k+d+N-1)hg .
  \end{align*}
  By \eqref{eq:H0}, the degree-zero cohomology is \(S\nu\) modulo the
  images of these two operators. Both images lie in the ideal \((f,h)\).
  The first is \(fS\), since \(k+d+2\ne0\). Modulo \(fS\), the second is
  \(hS\), since \(k+d+N-1\ne0\). The sum of the two images is therefore
  exactly \((f,h)\), which proves \eqref{eq:squarefreecohom}.
\end{proof}

\begin{corollary}\label{cor:rank2hessian}
  Every irreducible rank-two reflection group satisfying the Hessian
  condition admits a free realization by an invariant multiarrangement.
  It is obtained by giving the mirrors multiplicity one and the
  zero-lines of \(f_1\) multiplicity two.
\end{corollary}

\begin{proof}
  By \eqref{eq:hessianbasis}, there is an invariant field \(X_2\) with
  \(X_2(f_1)=d_2f_2\). If a linear factor occurred repeatedly in
  \(f_1\), it would divide every partial derivative of \(f_1\), hence
  also \(f_2\). This is impossible because \(f_1,f_2\) have only the
  origin as a common zero. So \(f_1\) is squarefree. The Hessian
  condition identifies the codegrees with \(0,d_2-d_1\), so
  \(d_2-d_1=N-2\) by \cref{lem:rank2invariants}.
  Applying \cref{prop:squarefreebasis} to \(f=f_1\) therefore gives an
  invariant basis of weights \(d_1,d_2\), vanishing in negative degrees,
  and the degree-zero cohomology \(S/(f_1,\eta(f_1))\,\nu\).

  To identify this quotient, write \(X_2=a\eps+b\eta\) in the invariant
  basis of \cref{lem:rank2invariants}. Its weight is \(N-2\), so \(b\)
  is a constant, and \(b\ne0\) because \(X_2\) and \(\eps\) are
  linearly independent. Hence
  \(d_2f_2=ad_1f_1+b\eta(f_1)\), and
  \((f_1,\eta(f_1))=(f_1,f_2)\).
  The isomorphism in \eqref{eq:squarefreecohom} now identifies the
  degree-zero cohomology with \(\Coinv_W\,\nu\) as a graded
  \(W\)-representation, completing the proof.
\end{proof}

\begin{example}
  For \(G_4\), the degrees are \(4,6\) and there are four mirrors.
None of the four distinct zero-lines of \(f_1\) is a mirror.
  Giving these new lines multiplicity two and the mirrors multiplicity
  one gives total multiplicity \(12\) and exponents \(5,7\). Its
  canonical complex realizes the \(24\)-dimensional coinvariant
  representation, with Hilbert series
  \(q^2(1+q+q^2+q^3)(1+q+\cdots+q^5)\).
\end{example}

\begin{corollary}\label{cor:rank2complete}
  An exceptional irreducible rank-two complex reflection group admits
  a free realization by an invariant multiarrangement if and only if
  it is not \(G_{12},G_{13}\), or \(G_{22}\).
\end{corollary}

\begin{proof}
  The twelve rank-two Shephard groups are covered by
  \cref{cor:rank2hessian}, and the other four positive cases by
  \cref{thm:rank2}. The three exclusions follow from
  \cref{cor:sixgroups}.
\end{proof}

\section{The rank-three groups \texorpdfstring{$G_{25}$ and $G_{26}$}{G25 and G26}}
\label{sec:hesse}

The two rank-three Shephard groups admit closely related multiarrangements
on the same set of twenty-one planes. Twelve of these are mirrors
of both groups, and the other nine are additional mirrors of \(G_{26}\).
We give the first twelve multiplicity one, and the remaining nine
multiplicity two for \(G_{25}\) or three for \(G_{26}\).
In \cref{prop:hesse-bases} we construct a basis of the logarithmic module
that works for both groups, and also when the nine multiplicities are
raised one at a time. This allows us to prove in
\cref{prop:hesseconcentration} that the cohomology is concentrated in
degree zero, by induction on these multiplicities: at each step, a
restriction to one of the nine planes reduces the assertion to the
rank-two \cref{lem:rank2concentration}. Finally, \cref{prop:hessejets}
gives common polynomial representatives for the canonical cohomology and
the coinvariant algebra.

In this section, \(D(F)\) denotes the logarithmic module of the
multiarrangement with defining polynomial \(F\). We use the unitary
models of \cite[\S10, eqs.~(10.3)--(10.4)]{ST}.
Let \(\omega\) be a primitive cube root of unity. In coordinates
\(x,y,z\), the group \(G_{25}\) is generated by the two diagonal
reflections multiplying \(y\) or \(z\) by \(\omega\), together with
\[
s(x,y,z)=(x,y,z)+\frac{\omega-1}{3}(x+y+z)(1,1,1).
\]
The group \(G_{26}\) is generated by the reflection multiplying
\(z\) by \(\omega\), the reflection \(s\), and the transposition of
\(y\) and \(z\). Its reflection arrangement consists of the twelve
mirrors of \(G_{25}\), whose pointwise stabilizers have order three,
and nine further mirrors, whose pointwise stabilizers have order two.

The defining polynomials of these two sets of mirrors are
\begin{equation}\label{eq:hesse-polynomials}
  A=xyz\bigl((x^3+y^3+z^3)^3-27x^3y^3z^3\bigr)
  \quad \text{and} \quad
  P=(x^3-y^3)(y^3-z^3)(z^3-x^3).
\end{equation}
The factors of \(A\) are \(x,y,z\) and the nine forms
\(x+\omega^ay+\omega^bz\), with \(a,b\in\{0,1,2\}\). The factors
of \(P\) are \(x-\omega^ay\), \(y-\omega^az\), and
\(z-\omega^ax\), with \(a\in\{0,1,2\}\). We see that \(A\) and \(P\)
are squarefree and relatively prime, of degrees twelve and nine.
In the notation \eqref{eq:QW}, \(Q_{G_{25}}=A\) and \(Q_{G_{26}}=AP\).
The group \(G_{26}\) permutes each family, since the two orders
of the pointwise stabilizers are different. It follows that \(P\)
transforms by a character. A reflection with mirror in \(A\) fixes \(P\), as one
sees by evaluation on that mirror. The transposition of \(y,z\)
negates \(P\). Thus \(P\) is invariant for \(G_{25}\), and \(P^2\) is
invariant for \(G_{26}\).

\subsection{How to obtain the two fields}
Both groups satisfy the Hessian condition and have \(d_1=6\). By
\eqref{eq:extra} and the discussion following it, a realizing
multiarrangement has defining polynomial \(cQ_WD\), where \(D\) is an
invariant product of linear forms of degree \(3d_1=18\). The polynomial
\(P^2\) is such an invariant for both groups. Since \(Q_{G_{25}}=A\) and
\(Q_{G_{26}}=AP\), this suggests the multiarrangements with defining
polynomials \(AP^2\) and \(AP^3\).

The basic degrees are \(6,9,12\) for \(G_{25}\) and \(6,12,18\) for
\(G_{26}\). The field \(P^e\eps\), with \(e=1\) for \(G_{25}\) and \(e=2\)
for \(G_{26}\), lies in \(D(AP^{e+1})\) and has weight \(9e\). We look for
two further fields, of weights \(6\) and \(12\), that serve both groups,
so they must be tangent to the nine planes of \(P\) to order three.
Following \eqref{eq:double-correction}, we obtain the field of weight
\(12\) from a field \(H\) of weight \(12-9=3\), by multiplying it by \(P\)
and subtracting a multiple of \(\eps\). Since \(P\) changes sign under the
transposition of \(y\) and \(z\), the field \(H\) should also change sign
under it, so that \(PH\) is invariant.

Write \(X=x^3,Y=y^3,Z=z^3\). A field of weight three that is invariant
under the reflections multiplying a single coordinate by \(\omega\) has
first coefficient \(x\) times a linear form in \(X,Y,Z\), and similarly
for the other two coefficients. The requirement that it changes sign
under the transpositions of coordinates leaves only one possibility, up
to scale:
\[
  H=x(Y-Z)\partial_x+y(Z-X)\partial_y+z(X-Y)\partial_z.
\]
Let \(K\) be the field of weight six obtained by applying \(H\) to the
coefficients of \(H\), so that \(K(\alpha)=H(H(\alpha))\) for every linear
form \(\alpha\).

\begin{lemma}\label{lem:hesse-start}
  The fields \(\eps,H,K\) form a basis of \(D(A)\).
  Under \(G_{26}\) the field \(H\) transforms by the same character
  as \(P\), and \(K\) is invariant.
\end{lemma}
\begin{proof}
  Clearly \(H(x)\) is divisible by \(x\), and
  \[
    H(x+y+z)=(x+y+z)(x-y)(y-z)(z-x).
  \]
  Coordinate symmetries give \(H\in D(A)\), whence also \(K\in D(A)\).
  The determinant is divisible by \(A\) and has degree \(1+4+7=12\).
  After factoring \(x,y,z\) out of the three rows and evaluating at
  \((1,0,0)\), its columns are
  \((1,1,1)^t,(0,-1,1)^t,(0,1,1)^t\). Hence
  \(\det(\eps,H,K)=-2A\), proving the basis assertion.

  Since \(\operatorname{div}H=0\) and
  \(\operatorname{div}(g\eps)=6g\) for \(g\in S_3\), the divergence-free
  fields of weight three in \(D(A)\) form the line \(\C H\).
  The group \(G_{26}\) therefore acts on it by a character. On each mirror of \(A\)
  the field is tangent and generically nonzero, as is clear for \(x=0\)
  and \(x+y+z=0\). The corresponding reflection therefore fixes \(H\).
  The transposition of \(y,z\) negates \(H\), proving the assertion
  about its character. Finally, the construction of \(K\) from \(H\)
  commutes with linear changes of coordinates and is quadratic in \(H\).
  Since \(G_{26}\) transforms \(H\) into \(\pm H\), it fixes \(K\).
\end{proof}

Multiplying \(H\) by \(P\) gives a field of weight twelve, which is
tangent to the nine planes of \(P\) only to first order. As in
\eqref{eq:double-correction}, with \(f=P\) and \(X=H\), we put
\[
  h=H(P),\qquad \psi=PH-h\eps .
\]
By \cref{lem:hesse-start}, \(PH\) is invariant under \(G_{26}\), and
therefore so are \(h\) and \(\psi\). By \eqref{eq:double-correction},
\(\psi(\alpha)\in\alpha^2S\) for every linear factor \(\alpha\) of \(P\).
The reflection of \(G_{26}\) with mirror \(\alpha=0\) has order two. In
coordinates consisting of \(\alpha\) and two linear forms fixed by this
reflection, the invariance of \(\psi\) shows that \(\psi(\alpha)\)
contains only odd powers of \(\alpha\). Hence \(\psi(\alpha)\in\alpha^3S\),
that is, \(\psi\) is tangent to the nine planes to order three.

For \(K\) we use the correction of \cref{prop:rank2basis}. The field
\(K\) is invariant, hence tangent to the nine planes of \(P\). For each
linear factor \(\alpha\) of \(P\), we subtract a multiple of \(\eps\) that
cancels the term of degree one in \(\alpha\) of \(K(\alpha)\). For
\(\alpha=u=x-y\), a direct computation gives
\[
 \left.\frac{K(u)}u\right|_{x=y}=-8X^2-20XZ+Z^2.
\]
The quadratic form in \(X,Y,Z\) that is symmetric under permutations
and has this restriction to \(x=y\) is
\[
 f=X^2+Y^2+Z^2-10(XY+YZ+ZX).
\]
By coordinate symmetry, \(\Theta=f\eps-K\) then satisfies
\(\Theta(\alpha)\in\alpha^2S\) for all nine linear factors \(\alpha\) of
\(P\). This property determines \(f\) among sextics, since the difference
of two choices would be divisible by \(P\), which has degree nine. Since
\(K\) is invariant and \(G_{26}\) permutes the nine planes, this uniqueness
shows that \(f\) is invariant. Thus \(f\) is a basic invariant of degree
six for both groups. The parity argument used for \(\psi\) shows that
\(\Theta\) is tangent to the nine planes to order three. For later use,
the first coefficient of \(\Theta\) is
\begin{equation}\label{eq:hesse-theta}
  \Theta(x)=x\bigl(X^2-7X(Y+Z)-14YZ\bigr)
\end{equation}
and the other two are given by cyclic permutation.

\begin{proposition}\label{prop:hesse-bases}
  For every divisor \(R\mid P^2\) we have
  \[
    E_R:=D(APR)=S(R\eps)\oplus S\Theta\oplus S\psi.
  \]
  For \(R=P,P^2\) these bases are invariant under \(G_{25},G_{26}\),
  respectively, and their weights are the basic degrees.
\end{proposition}
\begin{proof}
  The fields \(\Theta\) and \(\psi\) are tangent to the twelve planes of
  \(A\), since \(\eps,H,K\in D(A)\), and to the nine planes of \(P\) to
  order three. A plane of \(P\) has multiplicity at most three in
  \(APR\), so \(\Theta,\psi\in D(APR)\). Also \(R\eps\in D(APR)\), since
  \((R\eps)(\alpha)=R\alpha\) for every linear form \(\alpha\). By
  \cref{lem:hesse-start},
  \[
    \det(R\eps,\Theta,\psi)=\det(R\eps,-K,PH)=RP\det(\eps,H,K)=-2APR,
  \]
  and \cref{prop:saito} proves the first assertion. The second follows
  from the invariance of \(P\) under \(G_{25}\) and of \(P^2\), \(\Theta\)
  and \(\psi\) under \(G_{26}\), since the weights of \(P^e\eps\),
  \(\Theta\) and \(\psi\) are \(9e\), \(6\) and \(12\).
\end{proof}

The endpoint \(D(AP^3)\) is also covered by the results of Abe,
Enomoto, Feigin and Yoshinaga \cite[Thms.~3.4 and~3.11]{AEFY}, since
its multiplicities are one on the order-three mirrors and three on the
order-two mirrors of \(G_{26}\). The
explicit bases above additionally give the required weights and the
freeness of all intermediate, generally noninvariant,
multiarrangements. The \(G_{25}\) construction uses nine hyperplanes
outside its reflection arrangement.

\subsection{Restriction to one of the nine planes}\label{subsec:hesseconcentration}
We now prove that the cohomology of the canonical complexes
\(\BB(E_R)\) is concentrated in degree zero. We raise the multiplicities
of the nine planes of \(P\) one at a time, from \(E_1=D(AP)\) to
\(E_{P^2}=D(AP^3)\). By \cref{prop:hesse-bases}, at each step only the
first basis field changes, from \(R\eps\) to \(uR\eps\), where \(u\) is the
linear form of the plane whose multiplicity is raised. This makes it
easy to compare the two canonical complexes directly in polynomial
forms. Their quotient is a complex of forms on the plane \(u=0\), to
which \cref{lem:rank2concentration} applies. For the general
deletion--restriction sequence, in which the restriction carries the
Euler multiplicities of Abe, Terao and Wakefield \cite{ATW}, see
\cite{AD,Dotsenko} and \cite[Cor.~5.6]{V}.

\begin{proposition}\label{prop:hesseconcentration}
  For every \(R\mid P^2\) we have \(H^j\BB(E_R)=0\) for \(j<0\).
  In particular \(D(AP^2)\) and \(D(AP^3)\) are free realizations
  of \(G_{25}\) and \(G_{26}\), respectively.
\end{proposition}
\begin{proof}
  As in \cref{subsec:canonical}, we view \(\BB(E_R)\) as a complex of
  polynomial forms, and we write \(\mathcal K_R^i\) for its term of form
  degree \(i\), which corresponds to \(\BB^{i-3}(E_R)\). We must show that
  \(\mathcal K_R^\bullet\) has no cohomology in form degrees \(i<3\). We
  argue by induction on \(\deg R\).

  \medskip\noindent\emph{The case \(R=1\).} The Euler field belongs to
  \(E_1=D(AP)\), so contraction with \(\eps\) maps \(\mathcal K_1^i\) to
  \(\mathcal K_1^{i-1}\). On a homogeneous form of weight \(k\), the operator
  \(\dd\iota_\eps+\iota_\eps\dd=\mathcal L_\eps\) is multiplication by \(k\),
  and all weights are positive. Hence contraction with \(\eps\), divided by
  the weight, is a contracting homotopy, and \(\mathcal K_1^\bullet\) is
  acyclic.

  \medskip\noindent\emph{The induction step.} Suppose that the
  assertion holds for \(R\), and let \(u\) be a linear factor of \(P\) with
  \(uR\mid P^2\). The permutations of the coordinates and the scalings of
  single coordinates by powers of \(\omega\) permute the nine planes of
  \(P\) transitively. They preserve \(A\) and \(P\) up to nonzero scalars
  and fix \(\Theta\) and \(\psi\). Hence we may assume that \(u=x-y\).
  Write \(R=u^aT\) with
  \(a\in\{0,1\}\) and \(u\nmid T\). Since \(E_{uR}\subset E_R\), we have an
  exact sequence of complexes
  \[
    0\longrightarrow\mathcal K_{uR}^\bullet\longrightarrow
    \mathcal K_R^\bullet\longrightarrow
    \mathcal K_R^\bullet/\mathcal K_{uR}^\bullet\longrightarrow0 .
  \]
  By the long exact cohomology sequence, it suffices to show that the
  cohomology of the quotient complex vanishes in form degrees zero and
  one. We will first describe the logarithmic module on \(u=0\), then
  identify the quotient with a polynomial multiple of its canonical
  complex. By \cref{prop:hesse-bases}, the bases of \(E_R\) and \(E_{uR}\) differ only
  in their first fields \(R\eps\) and \(uR\eps\). Hence each term of the
  quotient is a free \(S/(u)\)-module, whose basis consists of the
  contractions of the wedge products of basis fields that contain
  \(R\eps\).

  \medskip\noindent\emph{The restricted multiarrangement.} Let \(L\) be
  the plane \(u=0\), with coordinates \(x,z\), and let the subscript \(L\)
  denote restriction to \(L\). Put \(S_L=\C[x,z]\) and
  \(\nu_L=\dd x\wedge\dd z\). The fields \(\Theta\) and \(\psi\) are tangent
  to \(L\), so their restrictions \(\Theta_L\) and \(\psi_L\) are vector
  fields on \(L\). We claim that they form a basis of the logarithmic
  module \(D(F)\) on \(L\), where
  \[
     F=(AP/u)_L=-3x^4z(x^3-z^3)^4(8x^3+z^3).
  \]
  The simple factors of \(F\) come from planes of \(A\), so the tangency of
  \(\Theta\) and \(\psi\) to these planes gives the required tangency. For
  the other factors, \eqref{eq:hesse-theta} gives
  \[
    \Theta_L(x)=-3x^4(2x^3+7z^3),\qquad
    \Theta_L(x-z)=-(x-z)^4(6x^3+10x^2z+4xz^2+z^3),
  \]
  and the scaling of \(z\) by \(\omega\) takes care of the lines
  \(x=\omega z\) and \(x=\omega^2z\). Since \(P\) vanishes on \(L\), we have
  \begin{equation}\label{eq:hesse-h}
    \psi_L=-h_L\eps_L,\qquad h_L=-6x^3(x^3-z^3)^3 ,
  \end{equation}
  so \(\psi_L\) has the required tangency as well. Finally, expand
  \(\det(\eps,\Theta,\psi)=-2AP\) along the row of the coordinate \(u\).
  The entries \(\Theta(u)\) and \(\psi(u)\) of that row are divisible by
  \(u^3\). Dividing by \(u\) and restricting to \(L\) therefore shows that
  \(\det(\Theta_L,\psi_L)\) is a nonzero constant multiple of \(F\). By
  \cref{prop:saito}, this proves the claim.

  \medskip\noindent\emph{Comparison with the plane.} We use the
  coordinates \(u,x,z\). For a polynomial form \(\beta\), define
  \(\Phi(\beta)\) by setting \(\dd u=0\) and extracting the coefficient
  of \(u^{a+1}\), which is a form on \(L\). After \(\dd u\) is set to zero,
  \(\dd\) differentiates only in \(x,z\), so \(\Phi\) commutes with \(\dd\).
  We have
  \(\nu=\dd u\wedge\dd x\wedge\dd z\), and the normal components of the
  basis fields are
  \[
    (R\eps)(u)=u^{a+1}T,\qquad \Theta(u),\ \psi(u)\in u^3S .
  \]
  Since \(a+1<3\), a direct computation gives, for \(g\in S\) and
  \(U=\Theta,\psi\),
  \[
    \Phi(\iota_{gR\eps}\nu)=(gT)_L\,\nu_L,\qquad
    \Phi(\iota_{gR\eps}\iota_U\nu)=-(gT)_L\,\iota_{U_L}\nu_L,\qquad
    \Phi(\iota_{gR\eps}\iota_\Theta\iota_\psi\nu)=2(gT)_LF,
  \]
  while \(\Phi\) vanishes on all contractions involving \(uR\eps\) and on
  all contractions involving only \(\Theta\) and \(\psi\). Together, these
  two kinds of contractions span \(\mathcal K_{uR}^\bullet\). Since \((gT)_L=0\) only
  when \(u\) divides \(g\), and since \(\Theta_L,\psi_L\) is a basis of
  \(D(F)\), it follows that \(\Phi\) induces an isomorphism of complexes
  \[
    \mathcal K_R^\bullet/\mathcal K_{uR}^\bullet \simeq
    T_L\bigl(FS_L \xrightarrow{\dd}
      \{\iota_U\nu_L:U\in D(F)\}\xrightarrow{\dd} S_L\nu_L\bigr).
  \]
  The right-hand side is the complex \(T_L\BB(D(F))\) of
  \cref{lem:rank2concentration} on \(L\), in form degrees \(0,1,2\).

  \medskip\noindent\emph{Conclusion.} The other eight planes of \(P\) meet \(L\)
  in the lines \(x=0\) and \(x^3=z^3\), so each linear factor of \(T_L\)
  divides \(F\). By \cref{lem:rank2concentration}, the cohomology of the
  quotient complex vanishes in form degrees zero and one. This completes
  the induction.
  The proposition now follows from \cref{prop:hesse-bases,lem:euler}.
\end{proof}

\subsection{Common polynomial representatives}
\label{subsec:hessejets}
For \(e=1,2\) let \(W=G_{25},G_{26}\), respectively. By
\cref{prop:hesseconcentration}, the module \(E_{P^e}=D(AP^{e+1})\), with
basis \(P^e\eps,\Theta,\psi\), is a free realization of \(W\). By
\eqref{eq:H0}, its degree-zero cohomology is \((S/M_e)\nu\), where
\[
  M_e=B_{P^e\eps}(S)+B_\Theta(S)+B_\psi(S).
\]
Here \(B_U\) is the operator \eqref{eq:BX}, so \(M_e\nu\) is the image of
the last differential. Passing from \(G_{25}\) to \(G_{26}\) multiplies just the
first basis field by \(P\). We shall see that the same holds for a
suitable choice of basic invariants. This allows us to choose polynomial
representatives for both groups at once.

\begin{proposition}\label{prop:hessejets}
There is a graded \(G_{26}\)-stable subspace \(C\subset S\) such that,
for \(e=1,2\), the quotient maps induce isomorphisms of graded
\(G_{26}\)-representations
\[
  S/M_e \ \longleftarrow\ \bigoplus_{j=0}^{e-1} P^j C\
  \longrightarrow\ S/(P^e,h,f)=\Coinv_W .
\]
For \(e=1\), the action of \(G_{26}\) on \(\Coinv_{G_{25}}\) is induced
by its action on \(S\) and extends the usual \(G_{25}\)-action.
\end{proposition}

\begin{proof}
Put \(I_e=(P^e,h,f)\), where \(h=H(P)\). To check that \(P^e,h,f\)
have only the origin as a common zero, it suffices by symmetry to work
on the plane \(x=y\). There \(h=-6x^3(x^3-z^3)^3\) by \eqref{eq:hesse-h}, while
\(f=z^6\) for \(x=0\) and \(f=-27x^6\) for \(x^3=z^3\).
Thus \(P^e,h,f\) form a homogeneous system of parameters, hence a regular
sequence. These invariants have the basic degrees of \(W\), so comparison
of Hilbert series gives \(S^W=\C[P^e,h,f]\).

Let \(\chi\) be the character of \(G_{26}\) on \(\C P\).
Under \(G_{26}\) the basis fields \(P^e\eps,\Theta,\psi\) transform
by \(\chi^e,1,1\), respectively, just as \(P^e,f,h\) do.
Hence both \(E_{P^e}\) and \(I_e\) are \(G_{26}\)-stable, even for
\(e=1\). Since the canonical differential is equivariant, its image
\(M_e\nu\) is stable, and so is \(M_e\).
The corresponding fields and polynomials also have the same weights.
Thus the character calculation of \cref{prop:weights}, using concentration
from \cref{prop:hesseconcentration} and cancelling the contribution of \(\nu\), gives
for every \(g\in G_{26}\)
\[
  \chi_{S/M_e}(g,q)
  =\chi_S(g,q)(1-\chi(g)^e q^{9e})(1-q^6)(1-q^{12})
  =\chi_{S/I_e}(g,q),
\]
where the last equality follows from the Koszul resolution of \(S/I_e\).

For \(a\in S_k\) we have \(B_{P^e\eps}(a)=(k+9e+3)P^e a\).
Since the other two fields are unchanged, we obtain
\[
  M_1=M_2+PS,\qquad I_1=I_2+PS.
\]
To represent the kernel of \(S/M_2\to S/M_1\) by multiples of \(P\),
put \(N=\{a\in S:Pa\in M_2\}\). This is a graded \(G_{26}\)-stable
subspace. On the coinvariant side the corresponding subspace is
\(I_1\), since \(P\) is a nonzerodivisor modulo \((h,f)\).
Multiplication by \(P\) raises degrees by nine and transforms by \(\chi\).
Thus we have two exact sequences of graded \(G_{26}\)-representations
\[
\begin{aligned}
  0&\longrightarrow q^9\chi\otimes S/N
    &&\xrightarrow{\ \cdot P\ } S/M_2
    &&\longrightarrow S/M_1 &&\longrightarrow 0,\\
  0&\longrightarrow q^9\chi\otimes S/I_1
    &&\xrightarrow{\ \cdot P\ } S/I_2
    &&\longrightarrow S/I_1 &&\longrightarrow 0.
\end{aligned}
\]
Comparing characters shows that \(S/N\), \(S/M_1\) and \(S/I_1\)
are isomorphic as graded \(G_{26}\)-representations.

We can therefore choose a graded \(G_{26}\)-stable common complement
\(C\) to \(N,M_1,I_1\) in \(S\). Indeed, in each degree and each
isotypic component we need a common complement to three subspaces of
the same dimension in the multiplicity space. Each complement condition
defines a nonempty open subset of the same Grassmannian. Since the
Grassmannian is irreducible, these open subsets have nonempty intersection.

By construction, \(C\) maps isomorphically onto both right-hand terms.
Since \(C\) is also complementary to \(N\) and \(I_1\), multiplication
by \(P\) followed by projection identifies \(C\) with the kernel in
each middle term, up to the indicated shift and character.
Thus every class in either middle term has a unique representative
of the form \(c_0+Pc_1\) with \(c_0,c_1\in C\). Since \(G_{26}\)
preserves both \(C\) and the line \(\C P\), it preserves \(PC\)
as well. All the indicated isomorphisms are therefore \(G_{26}\)-equivariant.
\end{proof}

\section{The multiarrangement classification}\label{sec:multiarrangements}
We now return to the question
of the first author from \cite{Dotsenko}: which exceptional
groups admit a realization by a twisted logarithmic de Rham complex of
an invariant multiarrangement? Let us first relate these complexes to
canonical complexes.

For a free multiarrangement \((\A,\mm)\) in dimension \(n\), the
logarithmic \(i\)-forms are the rational forms
\(\Omega^i(\A,\mm)=P_{\mm}^{-1}\BB^{i-n}(D(\A,\mm))\), where
\(\BB(D(\A,\mm))\) is viewed as a complex of polynomial forms as in
\cref{subsec:canonical} (see \cite[Sec.~2]{AD}). A family
\(\lambda=(\lambda_H)_{H\in\A}\) of complex numbers defines the closed
rational form
\[
  \omega_\lambda=\sum_{H\in\A}\lambda_H
      \frac{\dd\alpha_H}{\alpha_H},
\]
and the twisted complexes use the differentials
\(\dd+\omega_{\mm+\lambda}\wedge\) on logarithmic forms, where
\(\mm+\lambda=(m_H+\lambda_H)_{H\in\A}\). Since
\(\dd P_{\mm}=P_{\mm}\,\omega_{\mm}\), the product rule gives
\[
  P_{\mm}\bigl(\dd\beta+\omega_{\mm+\lambda}\wedge\beta\bigr)
  =\dd(P_{\mm}\beta)+\omega_\lambda\wedge P_{\mm}\beta .
\]
Thus multiplication by \(P_{\mm}\) identifies the twisted complex with
the canonical complex \(\BB(D(\A,\mm))\) in which the differential \(\dd\)
is replaced by \(\dd+\omega_\lambda\wedge\). For \(X\in D(\A,\mm)\),
\[
  \omega_\lambda(X)=\sum_{H\in\A}\lambda_H
      \frac{X(\alpha_H)}{\alpha_H}\in S,
\]
because every \(m_H\geq1\). By the contraction description in
\cref{subsec:canonical}, this implies that \(\omega_\lambda\wedge\)
preserves the canonical terms. For \(\lambda=0\) we obtain the canonical
differential, and all our positive results use \(\lambda=0\).

Now let \((\A,\mm)\) and \(\lambda\) be invariant, that is, \(W\) permutes
the hyperplanes and preserves both the multiplicities and the numbers
\(\lambda_H\). Write \(\chi_{\mm}\) for the character defined by
\(w\cdot P_{\mm}=\chi_{\mm}(w)P_{\mm}\). Multiplication by \(P_{\mm}\)
raises weights by \(\deg P_{\mm}\) and introduces this character.
We impose the realization conditions \eqref{eq:realization} on the
complex formed by the canonical terms, with the twisted differential
and with their original grading and \(W\)-action. Equivalently, the logarithmic cohomology must
be concentrated in degree \(n\), where, in its natural grading and
\(W\)-action, it is isomorphic to
\[
  q^{n-\deg P_{\mm}}\chi_{\mm}^{-1}\otimes\det(V^*)\otimes\Coinv_W.
\]

On the canonical side, only the differential changes. The proof of
\cref{prop:weights} uses the characters of the terms and concentration,
so a twisted realization still forces an invariant basis of
\(D(\A,\mm)\) with weights \(d_1,\ldots,d_n\). The obstructions of
\cref{sec:obstructions} use only such a basis and the bracket closure of
\(D(\A,\mm)\), so they apply verbatim to twisted complexes, and so do the
two obstructions below.

It remains to exclude realizations by multiarrangements for the seven
other groups that admit free realizations, namely the six real
exceptional groups and \(G_{32}\). We begin with an obstruction from the
lowest-weight invariant vector field.

\begin{proposition}\label{prop:eulernomulti}
  Suppose that
  \((\Der S)^W_{d_1}=\C f_1\eps\) and that \(f_1\) has no linear
  factor. Then \(W\) has no free realization by an invariant
  multiarrangement.
\end{proposition}

\begin{proof}
If \(D(\A,\mm)\) were a free realization, \cref{prop:weights} would
force \(f_1\eps\in D(\A,\mm)\). For every hyperplane
\(H=\ker\alpha_H\) in \(\A\), this implies
\[
  \alpha_H^{m_H}\mid f_1\eps(\alpha_H)=f_1\alpha_H.
\]
Since \(f_1\) has no linear factor, every multiplicity is
equal to one, so \((\A,\mm)\) is a simple arrangement.
But then \(\eps\in D(\A)\). This is impossible: a module with
positive homogeneous basis weights contains no nonzero field of
weight zero.
\end{proof}

\begin{corollary}\label{cor:realnomulti}
  None of the six real exceptional groups
  \(G_{23},G_{28},G_{30},G_{35},G_{36},G_{37}\) has a free realization
  by an invariant multiarrangement.
\end{corollary}

\begin{proof}
For each of these groups, \(d_1=2\) and the least positive codegree
is greater than two \cite[App.~D]{LT}. Hence every invariant field
of weight two is a scalar multiple of \(f_1\eps\). The invariant
quadratic form \(f_1\) is nondegenerate and has rank at least three,
so it is irreducible over \(\C\)
and \cref{prop:eulernomulti} applies.
\end{proof}

For \(G_{32}\), we use the orbit-size obstruction given in \cite{V}.
It concerns all invariant hyperplane
multiarrangements, including those with hyperplanes outside the
reflection arrangement.

\begin{proposition}[{\cite[Prop.~8.7]{V}}]\label{prop:G32}
There is no \(G_{32}\)-invariant multiarrangement
in \(\C^4\) of total multiplicity \(88\).
Therefore no invariant free multiarrangement gives a free realization
of \(G_{32}\).
\end{proposition}

\begin{proof}
The center of \(G_{32}\) is the scalar group \(\mu_6\), and
\[
  G_{32}/Z(G_{32})\simeq\operatorname{PSp}_4(3)
  \simeq\operatorname{PSU}_4(2),
\]
of order \(25920\) \cite[p.~63]{BonnafeG32}. Since the action on
\(\C^4\) is irreducible, no hyperplane is fixed by the whole group.
The scalar center fixes every hyperplane, so each hyperplane orbit
has size equal to the index of a proper subgroup of the projective
quotient. The maximal subgroup
indices of \(\operatorname{PSU}_4(2)\) are
\(27,36,40,40,45\) \cite{ATLAS}. Every proper subgroup is contained
in a maximal subgroup, and its index is a multiple of that maximal
subgroup's index. Hence every hyperplane orbit has size divisible
by at least one of \(27,36,40,45\).

An invariant total multiplicity is a nonnegative integer combination
of orbit sizes, because the multiplicity is constant on each orbit.
All the listed indices except \(40\) are divisible by \(9\), so
a total of \(88\) would imply \(88=40a+9b\) for nonnegative integers
\(a,b\). Reducing modulo nine gives \(a\equiv4\pmod9\), and
therefore \(40a\geq160\), a contradiction.

The degrees of \(G_{32}\) are \(12,18,24,30\). By
\cref{prop:weights}, a realizing logarithmic module would have
exponents \(13,19,25,31\), whose sum is \(88\). The Saito--Ziegler
criterion identifies this sum with total multiplicity, proving the
second assertion.
\end{proof}

\begin{proof}[Proof of \cref{thm:main}]
By \cref{prop:hessian}, the \(21\) exceptional groups that are
complexified real reflection groups or Shephard groups admit free
realizations, and \cref{thm:rank2} adds \(G_7,G_{11},G_{15},G_{19}\).
\Cref{cor:sixgroups,prop:G33,thm:G29G34} exclude the remaining nine
groups.

For multiarrangements, \cref{cor:rank2complete} gives the sixteen
positive rank-two cases, and \cref{prop:hesseconcentration} adds
\(G_{25},G_{26}\). Of the other seven groups with free realizations,
the six real exceptional groups are excluded by
\cref{cor:realnomulti}, and \(G_{32}\) by \cref{prop:G32}. This
exhausts the \(34\) exceptional groups.
\end{proof}

To summarize, the isomorphisms in \eqref{eq:realization} for the
eighteen multiarrangements are
given by the ordinary quotient map in \cref{cor:rank2hessian}, by
rescaling the normal jets in \cref{prop:planejets}, and by taking
common representatives in \cref{prop:hessejets}. Only the last
description uses a choice of splittings.

\subsection*{Acknowledgements}
The second author is grateful to the Beijing Institute for Mathematical Sciences and Applications (BIMSA) for hospitality during the work on this project.

Parts of this text were drafted and edited with the help of the AI assistant Claude 5.5, which was also used to check computations and arguments and to search the literature. ChatGPT-6.2 Astra helped to find the obstructions for
\(G_{29}\) and \(G_{34}\) in \cref{thm:G29G34}, and to construct
the bases used in \cref{prop:squarefreebasis} and in \cref{sec:hesse}. All statements and proofs were checked by the authors, who are responsible for their correctness.

\end{document}